\documentclass[12pt, oneside,reqno]{amsart}

\usepackage{amsmath, amsfonts, amssymb}
\usepackage{eucal}
\usepackage{mathrsfs}
\usepackage{latexsym}
\usepackage{bbm}
\usepackage{mathtools}
\usepackage{exscale}
\usepackage{cases}
\usepackage[nocompress]{cite}

\usepackage[pdfstartview=FitH,
            CJKbookmarks=true,
            bookmarksnumbered=true,
            bookmarksopen=true,
            colorlinks=true,
            linkcolor=blue,
            anchorcolor=blue,
            citecolor=red,
            urlcolor=blue
            ]{hyperref}

\numberwithin{equation}{section}
\newtheorem{theorem}{Theorem}[section]

\newtheorem{lemma}[theorem]{Lemma}
\newtheorem{corollary}[theorem]{Corollary}
\newtheorem{rema}[theorem]{Remark}
\newtheorem{proposition}[theorem]{Proposition}

\newtheorem{definition and theorem}[theorem]{Definition and Theorem}

\def\bl{\begin{lemma}}
\def\el{\end{lemma}}
\def\bc{\begin{corollary}}
\def\ec{\end{corollary}}
\def\bt{\begin{theorem}}
\def\et{\end{theorem}}

\newcommand{\kn}{\mathcal K^n}

\def\bp{\begin{proposition}}
\def\ep{\end{proposition}}
\def\be{\begin{equation}}
\def\ee{\end{equation}}
\def\baa{\begin{align*}}
\def\eaa{\end{align*}}

\allowdisplaybreaks[4]
\theoremstyle{plain}

\newtheorem{ThmABC}{Theorem}

\theoremstyle{remark}
\newcommand{\lsub}[1]{\hskip -1.0pt\lower.3ex\hbox{$_{#1}$}}

\theoremstyle{definition}

\newcommand{\wt}{\widetilde}

\newcommand{\sn}{S^{d}}

\newcommand{\Fm}{\mathcal F_m}

\newcommand{\Fo}{\mathcal F_0}

\newcommand{\clr}{\color{red}}

\newcommand{\tr}{\mathbb R}
\newcommand{\rn}{\mathbb R^n}
\newcommand{\tk}{\mathcal{K}}
\newcommand{\spn}{ \operatorname{span}}

\newcommand{\tH}{\mathcal{H}}
\newcommand{\tL}{\mathcal{L}}
\newcommand{\hn}{\mathcal{H}^{d}}

\newcommand{\Nu}{\boldsymbol{\nu}}

\newcommand{\rint}{\operatorname{relint}}
\newcommand{\rbd}{\operatorname{relbd}}
\newcommand{\nor}{{\mathop{\mathrm{Nor}}}}

\newcommand{\SmK}{\mathcal{S}_m(K)}

\newcommand{\spt}{\operatorname{supp}}
\newcommand{\ext}{\operatorname{ext}}
\newcommand{\conv}{\operatorname{conv}}
\newcommand{\aff}{\operatorname{aff}}
\newcommand{\ap}{\operatorname{ap}}
\newcommand{\apJ}{\operatorname{ap\p J}}
\newcommand{\aptan}{\mathop{\mathrm{ap\p Tan}}}
\newcommand{\dom}{\mathop{\mathrm{dom}}}
\newcommand{\Int}{\mathop{\mathrm{int}}}
\newcommand{\p}{{\mkern1.37mu }}

\newcommand{\pp}{{\bf p}}

\newcommand{\pt}{{\bf t}}
\newcommand{\Q}{\mathbb  Q}

\newcommand{\MT}{\mathbb T}
\newcommand{\J}{\operatorname{J}}
\newcommand{\MAM}{\operatorname{MA}}
\newcommand{\SP}{\operatorname{span}}

\newcommand{\dist}{\operatorname{dist}}
\newcommand{\im}{\operatorname{im}}
\newcommand{\Sym}{\operatorname{Sym}}
\newcommand{\TR}{\operatorname{tr}} 
\newcommand{\lf}{\left }
\newcommand{\rt}{\right }

\usepackage{bm} 

\title[Variational Theory of Mixed Volumes]{\Large The variational  theory  of  mixed volumes }

\author{  Dongmeng Xi  }

\begin{document}
\date{}

\maketitle
 
\begin{center}
\textit{ Dedicated to Erwin Lutwak on the occasion of his 80th birthday}
\end{center}

\begin{abstract}

This paper completes the variational theory of mixed volumes of convex bodies in $\rn $ initiated by A.D. Aleksandrov, who first proved the variational formula for volume. We establish variational formulas for  mixed volumes of convex bodies of all orders $m=1,...,n-1$, which extends Aleksandrov's pioneering work on volume ($m=n$). And thus bring the variational theory of mixed volumes to completion. 
 
As applications of the variational approach, we establish a weak solution to the mixed Christoffel--Minkowski problem in a new sense, and improve it to be a classical one under a new directly verifiable assumption. 
When $2\le m\le n-2$, our variational approach extends the celebrated result of Guan--Ma \cite{GM03} to the mixed setting,  and when $m=1$  the assumption  is much    weaker than that  of  Colesanti--Focardi--Guan--Salani \cite{CFGS} for the mixed Christoffel  problem.

%New problems connected to   integral geometry naturally arrises from the investigation of this variational theory, but we leave it for a further study.  

\end{abstract}

\footnote{No AI tools were used  for the research or composition of this paper.  }

\section{Introduction}
The theory of mixed volumes was founded by H. Minkowski and  further  developed   by A. D. Aleksandrov. 
The well-known Aleksandrov--Fenchel inequality of  mixed volumes lies in the heart of this theory.
 Aleksandrov brought a variational viewpoint of mixed volumes (one-sided variations) into this theory,
to introduce the other  fundamental objects --- the mixed area measures.
For the end-point case, 
he   established the celebrated Alekansdrov's variational principle for the volume (two-sided variations), and used it to solve the classical Minkowski problem. However, Aleksandrov had not complete his variational theory for all the mixed volumes, which would be expected to help solve the Christoffel--Minkowski problems. In this paper, we complete  this  variational theory of mixed volumes.

 %, and  $m\in \{1,...,d\}$ is an integer
 
Throughout the paper, we set $d=n-1$ for convenience. Denote by $\kn$   the class of all nonempty compact convex sets   in $\rn$, and denote by $\kn_{j}$ the subclass of $\kn$ consisting  of all the elements with dimension at least $j$, for $j=0,1,...,n$.  For each $K\in \kn$, let $h_K(y) = \max\{x\cdot y: x\in K\}$ be its support function.
For  $K_1,...,K_\ell \in \kn$ with $\ell \ge 1$  an integer, the volume of the Minkowski combination $t_1 K_1 + \cdots + t_\ell K_\ell$ with $t_i\ge 0$ is a polynomial in the $t_i$'s:
\be \label{def-mv}  V(t_1K_1+\cdots + t_\ell K_\ell) = \sum_{i_1,...,i_n =1}^\ell  t_{i_1}\cdots t_{i_n} \cdot V(K_{i_1},...,K_{i_n}).\ee
The coefficients $V(K_{i_1},...,K_{i_n})$, which are symmetric in its arguments, are called  {\it mixed volumes}.  Write $K[k]$ if the same set $K$ repeats $k$  times in this   expression.  As  special cases, the {\it quermassintegrals} $W_0(K),...,W_n(K)$ are
the mixed volumes of $K$ and the unit ball  $B^n$ 
\[ V(K[k],B^n[n-k]) =  W_{n-k}(K).  \]
In particular, $W_0(K) = V(K)$ is the volume, and $n W_1(K) = S(K)$ is the surface area.

Fix  $K_1,...,K_d \in \kn$. 
the functional $h_L \mapsto V(K_1,...,K_d,L)$ is linear and bounded, and can be extended to the span of   all support functions, which is dense in $C(\sn)$. By the Riesz representation theorem, there is a unique Radon measure $S(K_1,...,K_d;\cdot)$ such that 
\[ V(K_1,\ldots,K_d,L) = \frac1n\int_{\sn} h_L(v)\p dS(K_1,...,K_d;v) \qquad \text{for all} ~L \in \kn.\]
This   measure $S(K_1,...,K_d;\cdot)$ is called the {\it mixed area measure}, and is symmetric in the  $K_i$'s.  As a special case,   
\[S(K[m],B^n[d-m];\p \cdot \p) = S_m(K, \p \cdot \p)\]
is called {\it $m$-area measure},
where   $K$ repeats $m$ times and $B^n$ repeats $d-m$ times.  
 There were fruitful studies on the  mixed volumes and 
 the mixed area measures, including conjectures related to Aleksandrov--Fenchel inequality and the support of mixed area measures, see for example \cite{MSH11,HRW18,ShH23,vHW25,S14}.  
    
Given $L_1,...,L_{d-m} \in \kn_n$,  we  write the $(d-m)$-tuple as  ${\bm L} = (L_1,...,L_{d-m})$  for simplicity. The mixed area measures  play  roles of the   ``one-sided derivatives" of the mixed volume:
\[ \frac d{dt} \Big|_{t=0^+} V\lf ( (K+tQ)[m+1], \bm{L}\rt )= \frac{m+1}n\int_{S^{d}}h_Q(v) \p  dS(K[m], {\bm L}; v) \quad {\rm for~all ~}~Q\in \kn_n. \] 
In particular,   
\[ \frac d{dt} \Big|_{t=0^+} W_{d-m}(K+tL)= \frac{m+1}n\int_{S^{d}}h_L(v) dS_{m}(K,v), \quad {\rm for~all ~}~L\in \kn_n. \]

\vskip 3pt

\noindent {\bf Aleksandrov's Variational Theory.}
For the volume functional $V= W_{0}(\cdot)$, 
Aleksandrov established a   ``two-sided"  {\it   variation formula} in 1930s.  For $K\in \kn_n$ and $f\in C(\sn)$, 
\be \label{classAlex} \frac d{dt}\Big|_{t=0}W_0(K_t) = \int_{\sn} f(v) \p dS_d(K,v),\ee
where $K_t$ is the Wulff shape determined by $h_K+tf$:
\[ K_t   = \{ x\in\rn: x\cdot v \le h_{K}(v)+ t f(v), \quad \forall v\in \sn \}.  \]
This two-sided formula \eqref{classAlex} reduces  the classical Minkowski problem (see  Minkowski \cite{Mink97} and Aleksandrov \cite{Alek39}) for prescribing  $S_d(K,\cdot)$ to a simple optimization problem. For its studies during the past centrury, see   see for example, \cite{Pogor,ChengYau,Caff1,Caff}  and  the  survey    \cite{HYZ-survey}. 
Aleksandrov's variational method was widely extended  to study  many Minkowski-type problems,  see for example, \cite{L93jdg,HLYZ,LXYZ2020}. The landmark work of Huang--Lutwak--Yang--Zhang \cite{HLYZ} established the variational theory of dual quermassintegrals. Lutwak--Xi--Yang--Zhang \cite{LXYZ2020} dealt with singularities in the variation of chord integrals, with   the $(n-2)$-area measure arising as a limit case.   
However, all these  variation formulas are rooted in the Monge-Amp\`ere measures associated with the volume. What happens, if   the volume is replaced with other fundamental objects --- the mixed volumes of lower orders? However, there are  simple counterexamples so that the Aleksandrov-type  formula fails! 
Let $P $ be a convex polytope,   and  $f=1=h_{B^n}$ on $\sn$. It can be shown that even for quermassintegrals,
\be \label{cex} \frac d{dt}\Big|_{ t=0^+} W_{d-m}(P_t)  \neq   \frac d{dt}\Big|_{ t=0^-}W_{d-m}(P_t), \quad m=1,...,n-2, \ee
let alone general  mixed volumes $V(P_t[m+1],\bm L)$. Here \eqref{cex} means that both the left-derivative and right-derivative exist but they are not equal.  

In other words, Aleksandrov's variational theory is not complete! 
 Our first  purpose   is to fill the gap and complete this variational  theory for all the other  orders $m=1,...,n-2$. 

\vskip 5pt

\noindent{\bf Completion of the Variational Theory. } 
For  $K\in \kn$, denote by 
\[N(K,x) = \lf \{y\in \rn: x\cdot y= h_K(y) \rt\}\]
the {\it normal cone}  at $x\in \partial K$. 
For $j=0,...,d$, denote  $\partial_j K = \lf \{ x\in \partial K: \dim N(K,x) = n-j\rt\}.$
We define {\it $m$-tangential function space} $\Fm(K)$  as follows.  For $K\in \kn_{m+1}$,  define
\be \label{def-fm}
\begin{aligned}
 \Fm(K) := \Bigg\{f  \in C(\rn)   :      f(\lambda y) = \lambda f(y),~ \forall  \lambda \ge0,~  f|_{N(K,x)}~  \text{is linear},~ \forall x\in \bigcup_{j=m}^{d} \partial_j K \Bigg\}.	
\end{aligned}
 \ee 
 Here $f|_{N(K,x)}$ means the restriction to $N(K,x)$ of $f$. Let $\Fm^{\p S}(K)$ be the class of the restrictions to $\sn$ of functions in $\Fm(K)$, which is isometric to  $\Fm (K)$. 
Then $\Fm^{\p S}(K)$, $m=0,1,...,d$, are closed linear subspaces of $C(\sn)$ satisfying a chain of inclusions 
\[ \Fo^{\p S}(K) \subset \mathcal  F_1^{\p S}(K) \subset \cdots \subset \mathcal F_{d}^{\p S}(K) = C(\sn). \]
Observe that the vectors in $N(K,x)$, for $x\in \partial_j K$ with $j\ge m$, are  exactly  the $(d-m)$-exposed normals  whose closure is equal to $\spt S_m(K,\cdot)$ and contains $\spt S(K[m],\bm L)$ for arbitrary $\bm L$  (see Section \ref{sec-pre1}).  This explains the natural sturcture of $\Fm(K)$. 
Clearly, if $\dim N(K,x)=1$ holds for all $x\in \partial K$ (or equivalently, $\partial K$ is of class $C^1$), then $\Fm^{S}(K) = C(\sn)$ for all $m=0,1,...,d$.   

\vskip 3pt

 The following structural variation formula opens the door for  our variational   theory. 
 
\begin{ThmABC}\label{thmA}
	Let $K\in \tk^n_{m+1}$  with $o\in K$, 
	and $L_1,...,L_{d-m}\in \kn_n$.  Let $f\in \Fm(K)$  and   $K_t$ be the Wulff shape generated by $h_K+tf$:
		\[K_t= \lf \{x\in\rn:x\cdot v\leq h_K(v)+tf(v)\text{ for all }v\in \SP K \cup  (\SP K)^\perp \rt \}.\] 
		Then 
\be \label{e-twoside-mix} \frac{d}{dt}\Big|_{t=0} V(K_t[m+1],{\bm L}) = \frac{m+1}n\int_{\sn} f(v)\p  dS(K[m],{\bm L}; v). \ee
In particular, 
\[ \frac{d}{dt}\Big|_{t=0} W_{d-m}(K_t) = \frac{m+1}n \int_{\sn} f(v) \p dS_m(K,v).\]
\end{ThmABC}

Note that when $\dim K=n$ the above Wulff shape is the classical one.
Lying in the centre of the proof of Theorem \ref{thmA} is Lemma \ref{a.e.converge}, which gives the precise  differentiability of  $h_{K_t}$ on $(d-m)$-exposed normals of $K$.  

Building on Aleksandrov's   variation formula   for the volume functional (the last ordered mixed volume),     there are fruitful studies on the Minkowski-type problems, see for example the survey \cite{HYZ-survey}. 
Now, with Theorem \ref{thmA} in hand, it is natural to ask  what we can do for the general Christoffel--Minkowski problems.

\vskip 5pt
\noindent{\bf  Mixed Christoffel--Minkowski Problem.} Under what conditions on a finite Borel measure $\mu$ on $\sn$ does  there exist  a convex body $K$ that solves  
\begin{equation}\label{mcmp-measure}
	S(K[m],{\bm L};\cdot) = \mu?
\end{equation}  
When $L_1,...,L_{d-m}$ are of class $C^{2,+}$, or equivalently,   the support functions are $C^{2,+}$, 
the associated PDE that seeking $C^2$ solutions   can be written as 
\be \label{mcmp-pde} D_{v^\perp}\lf( D^2h_K [m], D^2h_{L_1},\ldots, D^2h_{L_{d-m}} \rt ) = \varphi,\ee
where the left-hand side means the mixed discriminant (see  \eqref{mixdet} for its definition) on $v^\perp$ of the   Euclidean Hessians $D^2h_K$ and $D^2h_{L_i}$.  Since the support function   is  viewed as positively  $1$-homogeneous on $\rn$, it holds that 
\[D^2h_K(v) |_{v^\perp}=  \nabla^2 h_K(v)+ h_K(v)I,\]
where $\nabla^2$ and $\nabla$ are with respect to the  standard spherical metric, and $I$ denotes the identity on $v^\perp$.    
When $h_K\in C^2$, the measure $S(K[m],{\bm L};\cdot)$ has a density  
\[ S_{K[m],\bm L} (v) = D_{v^\perp}\lf( D^2h_K [m], D^2h_{L_1},\ldots, D^2h_{L_{d-m}} \rt )(v).\]
If ${\bm L} = {B^n}[d-m]$, $D^2h_{L_i}$'s are equal to $I$, and then the density $S_{K[m],\bm L}$ reduces to $ S_m(D^2h_K)$,  the $m$-trace of $D^2h_K$. The related measure equation and PDE are 
\begin{equation}\label{cmp-measure}
	S_m(K,\cdot) = \mu, \qquad  \qquad      S_m(D^2h_K) = \varphi.
\end{equation}

When $m=d$,  \eqref{mcmp-measure} reduces to   the classical Minkowski problem.  When $2 \le m \le n-2$, so far, all existing approaches to   problem \eqref{cmp-measure} essentially used the constant-rank method in PDE, see \cite{GM03,CGM07,Caff85}. A landmark work is by Guan--Ma \cite{GM03}, who established a solution to \eqref{cmp-measure} 
under the assumption that
 $\mu$ has a strictly positive density  $\varphi \in C(\sn)$ such that  \be\label{cond-cgm} \text{the positively 1-homogeneous extension of}~ \varphi^{-1/m}~ \text{is convex on}~ \rn. \ee  
When $m=1$, only quite recently,  Colesanti-Focardi-Guan-Salani \cite{CFGS} established a constant rank theorem  for \eqref{mcmp-measure}  under a path of convexity assumptions, including \eqref{cond-cgm} and  a condition \cite[(15)]{CFGS}  as endpoints in the path.
The special case \eqref{cmp-measure} is the classical Christoffel problem, which dates back to Christoffel \cite{Christ65} in 1865,  see for example, \cite{F68,B69,LWW21c}.  
 Up to now, when $2\le m\le n-2$, there were no solutions  for  the mixed Christoffel--Minkowski problem  \eqref{mcmp-measure}.  
 
%\noindent{\bf   Weak solution}. Rather than a single fixed notion, the idea of a ``weak solution" is better understood as a general philosophy shaped by PDE and Functional Analysis:   one first seeks solutions in a larger function space, and then studies whether, under additional assumptions, such weak solutions are in fact classical solutions.  \vskip 5pt
 
Based on the variation formula establish in Theorem \ref{thmA}, we introduce the following new ``weak solutions".

\vskip 5pt

\noindent{\bf Weak solutions.}   
 \noindent Let $L_1,...,L_{d-m}\in \kn$.
We say $K$ is a {\it weak solution} to the mixed Christoffel--Minkowski problem \eqref{mcmp-measure}, if 
\be \label{def-mcmpweak1}\int_{\sn} f(v) \p d\mu (v) = \int_{\sn} f(v) \p dS(K[m],\bm L; v), \quad \forall f \in \Fm(K). \ee 
Respectively, we say $K$ is a ``classical solution" if   \eqref{mcmp-measure} holds, or equivalently, the above equation holds for all $f\in C(\sn)$. 
In particular,  $K$ is a   weak solution to   \eqref{cmp-measure}, if 
\be  \label{def-cmpweak0}\int_{\sn} f(v) d\mu (v) = \int_{\sn} f(v) dS_m(K,v), \quad \forall f \in \Fm(K). \ee

\vskip 5pt

In Section \ref{sec-var-weak}, we show the existence of weak solution. Then Sections \ref{sec7} and \ref{sec-strvar} give deep understanding on the structures of both the weak solution and the mixed area measure of general bodies. 
Based on a  concavity property of generalized curvature operator discovered in Section  \ref{sec-geom},  we propose the following sufficient condition. 
\be \label{mix-convexcd-sec1} \begin{aligned}
F_m(y,M)= \frac{D_{y^\perp}({M^{-1}[m],\bm A}(y))}{\varphi(y)}  \quad \text{is quasi-convex in}~(y,M) \text{~on~}  E \times \Sym_+(E^\perp) \\
\text{for each linear subspace ~} E\subset \rn \text{~with}~ 1\le \dim E\le n- m  \qquad \qquad 
 \end{aligned}
\ee
where $\bm A = (D^2h_{L_1},...,D^2h_{L_{d-m}})$, and $\Sym_+(V)$ denotes the set of positive definite symmetric linear maps on a linear space $V$. 
Now we  present our weak and classical solutions.   

\begin{ThmABC} \label{thmB}
Let  $L_1,...,L_{d-m} \in \kn_n$.	Let $\mu$ be a finite Borel measure on $\sn$ that is not concentrated in any great subsphere and satisfies
	\[ \int_{\sn} v \p d\mu(v) = 0.\] 
Then the mixed Christoffel--Minkowski problem \eqref{mcmp-measure} admits a weak solution $K\in \kn_{m+1}$ in the sense of \eqref{def-mcmpweak1}. 

Suppose $L_1,...,L_{d-m}$ are of class $C^{2,+}$. If  $\mu $ has a strictly positive density $\varphi \in C(\sn)$ 
whose positively $(-d)$-homogeneous extension satisfies the  assumption \eqref{mix-convexcd-sec1}, then the weak solution is the unique (up to translation) classical solution to  
\[S(K[m],{\bm L}; \cdot)   = \mu.\]	
\end{ThmABC} 

The proof of Theorem \ref{thmB} is divided into two parts: The weak solution  Theorem \ref{B.1-weak}, and the classical solution  Theorem \ref{B.2}. 
 
 Along with the study of the   weak solutions, new geometric measures in  integral geometry naturally arrises, which for polytopes play roles as the limit of chord measures proposed in \cite{LXYZ2020}, see    Remark \ref{r-weak} (5).   
  In Section \ref{sec7} we develop the convex geometric measure theory to establish measure representations.
  Section \ref{sec-strvar} we show that the weak solution   has  a certain integral identity over almost every normal cone whose dimension is  no more than $n-m$.

The motivation of proposing \eqref{mix-convexcd-sec1}  comes from a  geometric observation  established in Lemmas \ref{l-1concave} and \ref{l:breplinD2}:  
  For ``good" pairs $(x,y)$, $D^2h_K(y)$'s have the same image $E_x \subset N(K,x)^\perp$ for all  $y\in \rint N(K,x)$, and 
 \be \label{geom-yM-1}  y \mapsto (D^2h_K(y)|_{E_x})^{-1} \quad \text{is concave on}~ \rint N(K,x),\ee
 where ``$\rint$" means the relative interior.  
Informally, imagine that  we can directly take $M^{-1} = D^2h_K(y)|_{E_x}$ with $E = E_x^\perp$ into \eqref{mix-convexcd-sec1}.  Comparing it with the necessary condition \eqref{geom-yM-1},   we will have  both ``convexity" and ``concave", and then we can apply the integral identity in Section \ref{sub5.2} to obtain the classical solution.   
  See Remark   \ref{rem-class} for an earlier observation.

When $2\le m \le n-2$, the   classical solution to the mixed Christoffel--Minkowski problem \eqref{mcmp-measure} is new. In particular, when ${\bm L} = B^n[d-m]$, the assumption \eqref{mix-convexcd-sec1} reduces to  \eqref{cond-cgm}, and hence the classical solution recovers that of Guan--Ma  \cite{GM03} for the classical Christoffel--Minkowski problem \eqref{cmp-measure}. When $m=1$,    we show in Proposition \ref{p-weaker} that our assumption  \eqref{mix-convexcd-sec1} is much  weaker than that of Colesanti--Focardi--Guan--Salani \cite{CFGS},  where they assumed that $\varphi$ satisfies a path of convexity assumptions. Only one endpoint of their assumptions is needed, and that one is still slightly stronger than \eqref{mix-convexcd-sec1}.

%In particular,  Corollary \ref{geom-concave+}   exactly gives that for almost every $v$
%\[ S_m(D^2h_K)(\cdot )^{-1/m}  \quad \text{~is concave on~} \rint N(K,Dh_K(v)). \]
%Comparing to the Guan--Ma condition \eqref{cond-cgm}, we see that it actually gives a stronger reverse form of the above necessary condition. This intuitively explains why under such a condition the weak solution will be classical, since  ``convex + concave" gives ``linear". 

 %When ${\bm L} = B^n[d-m]$, the assumption \eqref{mix-convexcd-sec1} reduces to \eqref{cond-cgm}.

\section{Preliminaries} \label{sec-pre1}
 
This paper will use concepts and results from convex geometry and  convex analysis, as well as from geometric measure theory  and its applications and developments in convex geometry. So we divide them into four subsections. For details of these background,  we refer the reader to \cite{S14,Rockafellar,Fed,Rataj,Maggi,Folland}.
  
For convenience, both $x\cdot y$ and $\langle x,y \rangle$ will denote the inner product in $\rn$. We re-emphasize  that $d=n-1$ throughout this paper.  Each subspace of $\rn$ will   be understood as an inner product space. $\tH^k$ denotes the $k$-dimensional Hausdorff measure, $\tH^n$ is identified with the  Lebesgue measure $\tL^n$, and $\hn\llcorner_{\sn}$ is identified with the spherical Lebesgue measure. Here 
  $\mu\llcorner_A$ denotes the restriction of a Borel measure $\mu$ to a measurable subset $A$:
\[\mu{\p \llcorner_A}(\beta) = \mu(A\cap \beta),\qquad {\rm for ~Borel} ~\beta.\]    

Let $A\subset \rn$ be nonempty. Denote by $\aff A$ the affine hull of $A$. Denote $\dim A = \dim (\aff A)$. 
The distance function   to $A$ is denoted by $\dist(A,\cdot ) : \rn \to [0,\infty)$, or simply $d_A(\cdot)$.

Let $C_1,...,C_m$ be  linear transforms from a $k$-dimensional subspace $V\subset \rn$ into itself. 
Then the following   is a $k$-homogeneous polynomial    of $t_1,...,t_m \in \tr$,
\be \label{mixdet} \det_V \Big(t_1 C_1+\ldots  t_m C_m\Big) = \sum_{i_1=1}^{m}\ldots\sum_{i_{k}=1}^{m} t_{i_1}\ldots t_{i_{k}} \cdot D_V(C_{i_1},...,C_{i_{k}}).\ee 
Its coefficients $D_V(C_{i_1},...,C_{i_{k}})$, which are symmetric functions of   $C_{i_1},...,C_{i_{k}}$, are called the {\it mixed discriminants} of the linear transforms.

\subsection{Basic convex geometry} 
For basic convex geometry, we consult \cite{S14}. 
Assume $A\subset \rn $ is closed and convex. 
Denote by $P_A$ the {\it   projection map} from $\rn$ onto $A$. It holds that 
\[
d_A(y)=|y-P_A(y)|=\min_{x\in A}|y-x|.
\]
Both $d_A$ and $P_A$ are $1$-Lipschitz. Moreover, $d_K\in C^1(\rn \setminus A)$. When   $V \subset \rn$ is a linear subspace, $P_V$ is  the orthogonal projection onto $V$. 

Let $K\in \kn$. It is well-known that the sets $(\rint N(K,x))$'s  are either the same or disjoint; and the union of all $N(K,x)$ over $x\in\partial K$ is $\rn$.   
 We say $y\in \rn\setminus\{0\}$ is an  {\it outer normal vector} (for simplicity, a  \emph{normal}) at $x\in  K$, if $y\in N(K,x)$. When $|y|=1$, we call it a {\it unit normal}. 
The square of the distance function, $d_K^{\p 2}$, belongs to $C^1(\rn)$. For  $x\in \rn$ and $z\in \rn\setminus K$, it holds that
\be\label{e-dk2c1}  \nabla\lf(\frac{d_K^{\p 2}}{2}\rt)(x)=x-P_K(x)  \qquad {\rm and} \qquad
\nabla d_K(z)=\frac{z-P_K(z)}{d_K(z)}.
\ee
In particular, $\nabla d_K(z)$ is an outer unit normal of $K$ at $P_K(z)$. See e.g. \cite[Theorem 1.5.9]{S14}. 

The {\it normal bundle} of $K\in \kn$, denoted by $\nor K$, is given by 
\[ \nor K = \{(x,v) \in \partial K \times \sn:  x\cdot v = h_K(v)  \}. \]  
We use $\pi_1, \pi_2$ denote the maps $(x,y)  \mapsto x$ and $(x,y)  \mapsto y$, respectively. Usually, they are understood as maps 
from $\nor K\subset \tr^{2n}$ into $\partial K$ and into  $\sn$, respectively.
For $\beta \subset \partial K$  and $\omega\subset  \sn$, 
the {\it Gauss image} and the  {\it reverse  Gauss image} are defined by  
\[ \Nu_K(\beta) = \pi_2 (\pi_1^{-1}(\beta)) \subset \sn,  \qquad \Nu_K^*( \omega ) =  \pi_1 (\pi_2^{-1}(\omega)) \subset \partial K.\] 
For singletons, we write $\Nu_K(x)$ and  $\Nu_K^*(v)$ rather than $\Nu_K(\{x\})$ and $\Nu_K^*(\{v\})$. It holds that \[\Nu_K(x) = N(K,x)  \cap \sn,\] 
and $\Nu_K^*(v)$ is an exposed face of $K$. For each $x\in \partial_d  K$, the Gauss image $\Nu_K(x)$ is a singleton, and we denote the single value as 
$\nu_K(x)$. The map $\nu_K: \partial_d K \to \sn $ is called the {\it generalized Gauss map}.

When $A\subset \rn$ is convex, denote by $\rint A$ and $\rbd A$ the relative interior and boundary with respect   to the topology in the affine hull $\aff A$. For $\Nu_K(x) \subset \sn$, we denote 
\[ \rint \Nu_K(x) = \rint N(K,x) \cap \sn, \qquad {\rm and} \qquad  \rbd \Nu_K(x) = \rbd N(K,x) \cap \sn.\] 
For $\partial A$ and $\Int A$, we   mean the boundary and interior with respect to the topology in $\rn$. 

When $K\in \kn_n$ with $o\in \Int K$,  the 
{\it polar body} $K^\circ$ is given by  $K^\circ = \{y: x\cdot y \le 1\}$.
 In this case, it is convenient to consider the exposed faces of $K^\circ$ instead of  $N(K,x)$'s. For each $x\in \partial K$, denote 
\be \label{Qx} Q_x:= \{y \in \partial K^\circ : x\cdot y =1\} =   N(K,x)\p  \cap \partial K^{\circ}.\ee  
Denote the class of exposed faces of $K^\circ$ by  
\[\mathcal D_K : = \Big \{ Q_x : x\in \partial K \Big\}. \]
Then $\mathcal D_K$ is an  {\it  upper semi-continuous collection} of convex compact sets in $\rn$. That is,  whenever  $x_i \to \bar x  $ in $\partial K$ as $i\to \infty$ and $y_i \in Q_{x_i}$, there is a subsequence of $(y_i)$ that  converges to a point in $Q_{\bar x}$.

It is known that the support of the mixed area measure $S_m(K,\cdot)$ is equal to  the closure of the set of all {$(d-m)$-extreme normals} of $K$, which is equal to the closure of all $(d-m)$-exposed normals, see \cite{S14}. We omit those definitions  and directly state the result as
\[ \spt S_m(K,\cdot) = \overline{\bigcup_{j=m}^{d} \Nu_K(\partial_jK)} = \overline{\bigcup_{j=m}^{d} \Omega_j}. \]
By \cite[Theorem 2.2.5]{S14}, $S_m(K,\cdot)$ is actually concentrated on $ {\bigcup_{j=m}^{d} \Omega_j}$.
Generally, by the recent result of van Handel and Wang \cite[Theorem 1.8]{vHW25},  for arbitrary $L_1,...,L_{d-m}\in \kn$, 
\be \label{spt-mix}  S\Big (K[m],\bm L ; \sn \setminus \bigcup_{j=m}^{d} \Omega_j\Big ) = 0.\ee

\subsection{Basic convex analysis}
 For this part, we refer the reader to the books \cite{Rockafellar} and \cite{S14}. 
Let $f: \rn\to (-\infty, +\infty]$ be a extended real valued function, and denote $\dom f=\{x:f(x)<+\infty\}$. We say $f$ is {\it proper} if $\dom f\ne\emptyset$,
and {\it  closed} if it is lower semicontinuous.
In this paper, a {\it convex} function always means an extended real valued  function that is  closed, proper, and  convex.

Let  $f: \rn\to (-\infty, +\infty]$ be convex. 
For $x\in\dom f$, its {\it subdifferential} is given by
\[ \partial f(x) = \{ y\in \rn : f(z)\ge f(x) + \langle y,z-x \rangle
~ \text{for all}~ z \in \rn\}, \]
and $\partial f(z)=\emptyset$ for $z\notin\dom f$. It is   a closed subset, and $\partial f(z)\ne\emptyset$ for $z\in\rint(\dom f)$.
 $f$ is differentiable at $z$ if and only if $\partial f(z)$ is a singleton.  
The {\it subgradient graph} of $f$ is given by
\be \label{eq-subgraf}
G_{\partial f} = \{ (x,y) \in \rn \times \rn : y \in \partial F(x)  \}. \ee

The {\it Legendre-Fenchel transform} of $f$ is defined by
\[
f^*(y) = \sup \{ x\cdot y - f(x) : x\in \rn \}.
\]
It is also closed, proper and convex, and $f^{**}=f$. The duality  states that
\[ f(x)+f^*(y) \ge \langle x,y \rangle, \qquad \forall \p  x,y\in \rn. \]
Moreover,
\be\label{eq-Fenkl-dual}
y\in\partial f(x) \quad \Longleftrightarrow \quad f(x) + f^*(y) = \langle x,y\rangle \quad \Longleftrightarrow \quad x\in\partial f^*(y). 
\ee
 
Let $K\in \kn$. The related  {\it Asplund function}  is  
\be \label{as} f(z) = \frac{|z|^2- d_K(z)^2 }{2} = \sup\lf\{ z\cdot x - \frac{|x|^2}2 : x\in K \rt\}= F^*(z), \ee 
where $F$ is given by
\[ F(x) = \frac{|x|^2}2 \quad  {\rm for}  \quad x\in K, \qquad {\rm and} \qquad  F(x) = +\infty \quad  {\rm for}\quad x\notin K.\]
It follows from \eqref{e-dk2c1} that
\be \label{Dfas} \nabla f(z) = P_K(z). \ee

\noindent {\it Second derivative in the sense of Aleksandrov.}
Let $f: \rn \to (0,\infty]$ be a  convex function. Then,   for $\tL^n$-a.e.  $x\in \rn$,  $f$ is differantiable at $x$ and there is a positive semi-definite symmetric map $D^2f(x)$ such that 
\[f(y) - f(x) = Df(x)\cdot(y-x) + (y-x)\cdot D^2f(x)[(y-x)] + o(|y-x|^2).\]
In this paper, ``second derivative of a convex function" is always  in   Aleksandrov's sense. 
If in addition, $f$ is positively $1$-homogeneous, then $f$ is twice differentiable for $\hn$-a.e. $v\in \sn$;  
For $y\in \partial f(x)$, we have 
$f(x) = y \cdot x$.  

\vskip 3pt

\noindent{\it Mixed Monge-Amp\`ere measure.}    
Let $f_1,\ldots,f_k:\tr^n\to(-\infty,+\infty]$ be   convex functions, and let $\Omega$ be a nonempty open convex set contained in $ \bigcap_{i=1}^k \dom f_i$.
For $t_1, \ldots, t_k\ge0$ and every Borel set $E$ with compact closure in $\Omega$, the following homogeneous polynomial expansion holds:
\be\label{def-MA}
\tL^n\lf(\partial \Big(\sum_{i=1}^k t_i f_i\Big)(E)\rt)
= \sum_{|\alpha|=n} \frac{n!}{\alpha_1!\cdots\alpha_k!}\,
t_1^{\alpha_1}\cdots t_k^{\alpha_k}\p  \MAM\!\left(f_1[\alpha_1],\ldots,f_k[\alpha_k]\right)(E),
\ee
where $\alpha\in\mathbb N^k$, $|\alpha|=\alpha_1+\cdots+\alpha_k$, and $f_i[\alpha_i]$ means that $f_i$  repeats  $\alpha_i$ times.
The  coefficients in \eqref{def-MA} define nonnegative $\sigma$-finite Radon measures   on $\Omega$, called the {\it mixed Monge--Amp\`ere measures}, which are symmetric in its arguments $f_i$'s.

\vskip 3pt

\subsection{Geometric measure theory (GMT)}

In this paper, once a Borel measure is introduced, we automatically pass to its completion. For background on basic measure theory, see, e.g., \cite{Folland}.

Next, we collect some definitions and notation from geometric  measure theory; see, e.g., \cite{Fed,Maggi,Sim}, especially \cite[3.2.16, 3.2.19]{Fed}.  Note that these terminologies and notation   vary between references or have equivalent  
definitions. We specify our conventions below. 

    \vskip 3pt   
\noindent{\it Rectifiability.}  
Let $k,j\in \{0,1,...,n\}.$  
Let   $S\subset\rn$ be a  set. It is called  
{\it $k$-rectifiable} if $S=\psi(A)$ for some bounded set   
$A\subset\tr^k$ and some Lipschitz map $\psi:A\to\rn$. 
In particular, $\tH^k(S)<\infty$. It is called  {\it countably $k$-rectifiable} if there   are compact sets  
$A_i\subset\mathbb R^k$ and Lipschitz maps 
$\psi_i:A_i\to\mathbb R^n$ such that 
\[ 
\tH^k\left(S \setminus\bigcup_{i=1}^{\infty}\psi_i(A_i) 
\right)=0. 
\] 
The sets $A_i$ may be chosen to be compact and the maps $\psi_i$ to be bi-Lipschitz (see e.g. \cite{Fed}).  
We call such a pair $(A_i,\psi_i)$ as a
\emph{bi-Lipschitz chart}.

\vskip 3pt

\noindent{\it Approximate limit, differential, and tangent plane.}
For $E\subset\rn$, we will use the following notations of upper density and density:
\[ \Theta^{*k}(E,x) := \limsup_{r\downarrow0} \frac{\tH^k(E\cap B(x,r))}{\omega_k r^k}, \qquad
\Theta^k(E,x):= \lim_{r\downarrow0} \frac{\tH^k(E\cap B(x,r))}{\omega_k r^k}, \]
where the latter is defined when the limit exists. 
Here $B(x,r)$ means the open ball centered at $x$ with radius $r>0$, and $\omega_k$ denotes the $k$-volume of the unit $k$-ball. 

The density theorem implies that if $E$ is countably $k$-rectifiable with $\tH^k(E)<\infty$, then $\Theta^k(E,x)=1$ for $\tH^k$-a.e. $x\in E$. 

For an $\tH^k$-measurable set $S\subset\rn$ and a
 measurable map $f: S\to \tr^m$, we say that $f$
 has an {\it approximate limit} $b$ at a point $x$ with $\Theta^{*k}(S,x)>0$, and write
\[ \ap\lim_{ S\ni y\to x} f(y) = b, \] 
if  for every $\varepsilon>0$ 
\[ \Theta^k(S\cap \{|f-b|>\varepsilon\}, x) = 0.\]
We say $f$ is {\it approximately continuous} at $x$ if $\ap \lim_{S\ni y\to x}f(y) = f(x)<\infty$.

A $k$-dimensional  linear subspace $T \subset \rn$ is called an {\it approximate tangent plane} to $S$  at $x\in S$ if $\Theta^{*k} (S,x)>0$ and
\[ \ap\lim_{S\ni y\to x}  \frac {\dist(y-x,T)}{ | y-x|}=0. \]
If $S$ is $\tH^k$-measurable and  $k$-rectifiable, then  for $\tH^k$-a.e. $x\in S$,  $\Theta^k(S,x)=1$ and the approximate  tangent plane exists  and is unique; see \cite[3.2.19]{Fed}.  At  these points we denote the  space by $\aptan^k(S,x)$.   In particular,  this applies  to $S = \psi(A)$ when  $A$  is  bounded and Borel and $\psi$ is Lipschitz.

 On an  $\tH^k$-measurable  $k$-rectifiable set $S$, 
  at $x$ where $T_x = \aptan^k (S,x)$  exists, 
  we say   $f: S \to  \tr^l$ 
is {\it  approximately differentiable},   if there is a linear map
$L : T_x \to \tr^l$ such that
\be \label{ad}
\ap\lim_{S\ni y\to x} \frac{ |f(y)-f(x)-L(P_{T_x}(y-x))|}{|y-x|}=0. \ee
The map  $L$ is unique and is denoted by $\ap Df(x)$.  

Let $S\subset\mathbb R^n$ be $\tH^k$-measurable and
countably $k$-rectifiable, with $\tH^k(S)<\infty$.
Let $(A,\psi)$ be a bi-Lipschitz chart of $S$
with $A\subset \tr^k$ compact. Suppose  $a\in A\cap \psi^{-1}(S)$ satisfies that $\psi$ is differentiable at $a$, and 
\be\label{dst-rqwr}
\Theta^k(\psi^{-1}(S),a) = 1,
\qquad
\Theta^k(S,\psi(a)) = 1.
\ee
At these points, which are $\tH^k$ almost everywhere, 
\be \label{ch} \aptan\nolimits^k (S,\psi(a)) =D\psi(a)(\mathbb R^k). \ee   
The {\it approximate $k$-dimensional Jacobian} is defined by
\[ \apJ_k f(x) :=  \lf \|\bigwedge \nolimits^k \ap Df(x)\rt \|,
\]
where $\|\cdot\|$ denotes the operator norm, namely
\[
\left\|\bigwedge\nolimits^k \ap Df(x)\right\|
=
\sup_{\substack{\xi\in\bigwedge^k T_x\\|\xi|=1}}
\lf|
\left(\bigwedge\nolimits^k \ap Df(x)\right)\xi
\right|,
\]
with convention $\apJ_0 f(x)=1$. %Here $|\cdot|$ denotes  the norms on   the exterior powers induced by the   inner  product.  
\vskip 3pt

\noindent{\it Coarea formula.} The following version  is due to Federer \cite[pp. 300--301]{Fed78}; 
see also \cite[Lemma 2.1]{HS}.    
Assume $0\le k \le j \le \ell$ are integers. Let $S \subset \tr^\ell$ be $\tH^j$-measurable and countably $j$-rectifiable  with $\tH^j(S)<\infty$, and $A \subset \tr^\ell$ be $\tH^k$-measurable and countably $k$-rectifiable with $\tH^k(A)<\infty$. 
Then, for every $\tH^j$-measurable function 
$g :S \to [0,\infty]$, 
\be\label{coarea} \int_{S} g(x) \p \apJ_k f(x)\p d\tH^j(x)
= \int_A \Big( \int_{f^{-1}\{y\} } g(x)\p d\tH^{j-k} (x)
\Big) d\tH^k(y). \ee

\subsection{Convex geometric measure theory}\label{sub2.4}
Let $K\in \kn$, and   $k,j\in \{0,1,...,d\}$. Recall that we have defined $\partial_jK$ to be the set of all $x\in\partial K$ so that $\dim N(K,x) = n-j$. For convenience, we denote  
\[ \Omega_{j}=  \Nu_K(\partial_jK), \]
and we see that $\spt S_m(K,\cdot )$ equals the closure of $\Omega_m\cup \cdots \cup \Omega_d$. Similarly, we denote 
\[\Omega^k = \{ v\in \sn:  \dim \Nu_K^*(v) = d-k\} \quad {\rm and}\quad \partial^{k} K =   \Nu_K^*(\Omega^k).\]
Note that $\Omega_j$ and $\Omega^k $ also depend on $K$. 

While the sets $\partial_0K,..., \partial_{d}K$ form a disjoint partition of $\partial K$, the sets $\Omega^0,...,\Omega^{d}$ form a disjoint partition of $\sn$. In particular, $\Omega^d$ is the subset of $\sn$ where $h_K$ is differentiable. 
It was proved by Anderson and Klee  \cite{andklee} that $\partial_jK$ is countably $j$-rectifiable. Alberti \cite{Albt}  showed a stronger version that $\partial_jK$ is countably $j$-rectifiable of class $C^2$ (this notion will not be used in the current paper).  Note that    
what they directly considered was the set 
$ \partial_0 K\cup \ldots \cup \partial_j K,$
but $\tH^j(\partial_i K) = 0$ for all $i<j$.

  {\it  Generalized principal curvatures} were defined by Z\"ahle \cite{zahle86}, see also Schneider \cite{S14}. They can be simply introduced as follows. 
Note that the  map $(x,v)\mapsto x+v$ is bi-Lipschitz 
between $\nor K$ and $\partial(K+B^n)$, so that $\nor K$ is $d$-rectifiable.   
Denote by $\nu_1:\partial (K+B^n) \to \sn $   the Gauss map of $K+B$. Then at $z= x+v$,   
\[ v=  \nu_1(z) = z-P_K(z) \] 
is $1$-Lipschitz in $z$. Denote  the eigenvalues of the   differential  $D\nu_1(x+v)|_{v^\perp}$  by  $0\le\lambda_1(x,v) \le \cdots \le\lambda_{d}(x,v) \le 1$.
The {\it generalized principal curvatures} of $K$ at $(x,v)$ are then given by 
\be \label{def-gcurv}  k_i(x,v)=\frac{\lambda_i(x,v)}{1-\lambda_i(x,v)},  \qquad i=1,\ldots,d, \ee 
with $k_i(x,v)=+\infty$ when $\lambda_i=1$. The  {\it generalized  principal directions} $b_1(x,v),...,b_{d}(x,v) \in v^\perp$  of $K$ at $(x,v)$   are  the orthonormal eigenvectors  of $D\nu_1$ at $(x+v)$ corresponding to $\lambda_1,...,\lambda_{d}$.  Denote by $r_i(x,v) = 1/k_i(x,v) \in [0,\infty]$   the {\it  generalized principal curvature radii}. 
 Z\"ahle \cite{zahle86} applied the coarea formula to represent the generalized curvature measures 
by  using these notions. In Schneider's book  \cite{S14} it is called support measure   that have the area measure and curvature measure as its marginals.

It was shown by Hug (see e.g. Schneider \cite[pp. 130]{S14}) that if $D^2h_K$ exists at $v$, then its  eigenvalues are exactly $0\le r_d(x,v) \le \cdots \le  r_1(x,v) <\infty $ with $x = Dh_K(v)$. 
The $d$-rectifiable set $\nor K$ has its approximate tangent space $\aptan^d(\nor K,{(x,v)})$ for $\hn$-a.e. $(x,v) \in \nor K$. 
The tangent plane $\aptan^d(\nor K,{(x,v)})$ exists when  $\nu_1$ is differentiable at $(x+v)$.  In her paper, Z\"ahle also formulated  an orthonormal basis of $\aptan^d(\nor K,{(x,v)})$ in the following form
\be \label{zl-basis}   a_i(x,v) = \left( \frac{r_i(x,v)}{\sqrt{1+ r_i^2(x,v)}} b_i(x,v), \frac{1}{\sqrt{1+ r_i^2(x,v)}} b_i(x,v) \right), \qquad i=1,...,d,\ee
where $\{b_1(x,v),...,b_d(x,v)\}$ is the orthonormal basis of $v^\perp$ as mentioned above. 
When $r_i=\infty$, it is  understood as $1/\sqrt{1+r_i^2} = 0$ and $r_i/\sqrt{1+r_i^2} = 1$, and 
the  $a_i=(b_i,0)$.
  
It was also shown by Z\"ahle \cite{zahle86} that  the {\it support measure} can be written as 
    \be\label{rep-zahle} \Sigma_m(K,\eta) = \int_{\eta \p  \subset \nor K}   
    \wt S_m(x,v) \, d\hn(x,v), \qquad {\rm for~ Borel}~ \eta \subset \nor K,  \ee
 where         
  \[\wt S_m(x,v) =  \sum_{ \substack{ I\subset \{1,...,d\} \\|I| = m }} \bigg( \prod_{i\in I} \frac{r_{i}(x,v) }{\sqrt{1+r_{i}(x,v)^2}} \cdot \prod_{j\notin I} \frac1{\sqrt{1+r_j(x,v)^2}} \bigg).  \]   
It can be obtained from Z\"ahle \cite{zahle86}  that for $\ap D\pi_1(x,v)$   from $\aptan^d(\nor K, (x,v))$ into $  \aptan^d(\partial K, x)$        and $\ap D\pi_2(x,v)$   from $\aptan^d(\nor K, (x,v))$ into $\aptan^d(\sn, v)$,
 \be\label{apj12} \apJ_d \pi_1 (x,v) = \prod_{i=1}^d \frac{r_i(x,v)}{\sqrt{1+r_i(x,v)^2}}, \qquad   \apJ_d \pi_2 (x,v) = \prod_{i=1}^d \frac{1}{\sqrt{1+r_i(x,v)^2}}.\ee       
See also Hug \cite{Hug98} and \cite{HS}.   
Moreover, when $r_1(x,v) < \infty$, we  have
\[ \apJ \pi_2(x,v) >0, \qquad S_m(D^2h_K)(v) = \frac{\wt S_m(x,v)}{\apJ \pi_2(x,v)}, \qquad {\rm for~}~\hn\text{-a.e.} ~ (x,v)\in \nor K. \]
        
  Let $K_1,...,K_{j} \in \kn$ with  $j\ge 1$   an integer. The {mixed area measure}  satisfies the following Steiner formula. For $t_1,...,t_{j}>0$,  
\be \label{def-gc-mmt-mix} S_d\p (t_1K_1+\cdots + t_{j}K_{j}, \beta ) = \sum_{|\alpha|=d}  t_{1}^{\alpha_1}\cdots t_{j}^{\alpha_j} \frac{d!}{\alpha_1!\cdots \alpha_j!} \cdot  S(K_1[\alpha_1],...,K_j[\alpha_j];\beta),    \ee 
for every Borel $\beta\subset \sn$, where  the summation is over all $\alpha\in\mathbb N_0^j$ satisfying $d=|\alpha|=\alpha_1+\cdots+\alpha_j$, and $K_i[\alpha_i]$ means $K_i$ appears 
$\alpha_i$ times.

\section{Variation formula and  Weak solution}\label{sec-var-weak}

This section aims to establish Theorem \ref{thmA} and the first assertion of Theorem \ref{thmB}.   
Note that $V(K[m+1],\bm L)$ can be positive even if $\dim K=m+1$.  

  \begin{lemma} \label{keepdim}
  Let $K\in \kn_{m+1}$ with $o\in K$,  and $f\in \Fm(K)$.  Let  $K_t$ be the Wulff shape generated by $h_K+ tf$: 
	\[K_t=\{x\in\rn:x\cdot v\leq h_K(v)+tf(v)\text{ for all }v\in v\in \SP K \cup  (\SP K)^\perp\}.\]
Then  there exists  $\delta>0$, such that 
\[ K_t \in  \kn_{m+1}, \quad \forall t\in (-\delta,\delta). \]	
\end{lemma}

\begin{proof}
Denote $V = \SP K$, and set 
$ k= \dim V \ge m+1$.   
Denote by $N^V(K,x)$, $x\in K$ the normal cone of $K\subset V$  in the ambient space $V$. 
%Denote 
%\[   \begin{aligned}
% \Fm^V(K) = \bigg\{f  \in C(V) ~ \big|  ~   & f(\lambda y) = \lambda f(y), \quad \text{for all}~ \lambda >0,\\
%& \qquad  f|_{N^V(K,x)} ~ \text{is linear on}~N^V(K,x),~ \forall x\in \bigcup_{j=m}^{k-1} \partial_j^V K \bigg\}.	
%\end{aligned}
 %\] 
%Note that $\partial_j^VK = \partial_jK $ for $j=0,...,k-1$, and $\partial_jK = \emptyset$ for $j\ge k$.

Clearly, $N(K,x) = N^V(K,x) + V^\perp$, for each $x\in K$. 
By the definition of $\Fm(K)$, there exists   $z_0\in V^\perp $ such that $f(w) = w\cdot z_0$ for all $w\in V^\perp.$
It follows that  
\be\label{eq-trans-V} K_t = \{x\in V: x\cdot v\le h_K(v)+t f(v)~ \text{for all } v\in \sn \cap V \} + tz_0 = K_t^V + tz_0.\ee 
Here $K_t^V$ denotes the set in the middle term of \eqref{eq-trans-V}, that is, the Wulff shape generated by $h_K+tf$ in $V$. 

Since $h_K > 0 $ on $V$, there exists $\delta>0$  such that $h_K+ tf >0$ on $\sn\cap V$ for all $ t\in [-\delta,\delta]$. Now  \eqref{eq-trans-V} implies that $K_t\in \kn_{m+1}$. 
\end{proof}

The upcoming lemma  exactly describes where the support functions are differentiable in Aleksandrov's sense, and is crucial in the proof of Theorem A. 

\begin{lemma}\label{a.e.converge} Let $K\in \kn_{m+1}$     and $f\in \Fm(K)$.  
Then  for every  $v\in \Omega_j$ with $j\ge m$, we have
\be\label{eq-a.e.c.} 
\frac{d}{dt}\Big|_{t=0} h_{K_t}(v) = f(v). 
\ee	
\end{lemma}

\begin{proof} 
Since \eqref{eq-a.e.c.} is translation invariant in $K$, we may assume $o\in \rint K$. If $K\subset V=\aff K$, by     \eqref{eq-trans-V},  it suffices to prove the lemma in the ambient space $V$. 

Thus, we may assume without loss of generality that $\dim K=n$ and $o\in \Int K$, so that $h_K>0$ on $\sn$. 
Let $v\in N(K,x) $ for some $x\in \partial_j K$  with $j \ge m$.    We proceed the proof in the following three steps.

  \vskip 3pt
  
 \noindent{\it Step 1.} Suppose $f > 0$. 	We will show that for each   $\lambda \in (0,1)$, there exists a $\delta>0$ (depending on $\lambda,  x, v, f, K$) such that
 \[ \lambda f(v) \le   \frac{h_{K_t}(v)-h_K(v)}t \le  f(v),\] 
for all $t\in (0,\delta)$.	
  	
Since  $f$ belongs to $\Fm(K)$, there exists $z\in \rn$ such that  
$ f(w) = z\cdot w,  ~  \forall w\in N(K,x).$ 
We will show that there exists   $\delta>0$ such that  
\be \label{varlem-s1}  (x+ \lambda t z)\cdot w < h_K(w) + tf(w), \quad \forall w\in\sn, ~ \forall t \in (0, \delta). \ee
Since  $0<\lambda<1$, we have
\[ \lambda  z\cdot w - f(w) < 0, \quad \forall w\in \Nu_K(x) = N(K,x)\cap \sn.  \] 
Since $f\in C(\sn)$ and $\Nu_K(x)$ is compact, 
there exists a  (relatively open) neighborhood $N_\varepsilon\subset \sn$ of $\Nu_K(x)$ such that 
 $$\lambda  z\cdot w - f(w) < 0, \quad \forall w\in N_\varepsilon.$$
Then
\[ t (\lambda  z\cdot w - f(w)) < 0 \le  h_K(w) - x\cdot w, \quad \forall w\in N_\varepsilon,  ~ \forall t>0. \]

%Note that  $h_K(w) = x\cdot w,  \forall w\in N(K,x), $   and  $h_K(w) > x\cdot w,    \forall w\in \sn\setminus N(K,x). $ 

Since $\sn \setminus N_\varepsilon$ is compact, and $h_K(w) - x\cdot w>0$ on $\sn \setminus N_\varepsilon$,
there exists   $c_0>0$, such that 
$$h_K(w) - x\cdot w \ge c_0, \quad \forall w\in \sn \setminus N_\varepsilon.$$ 
Meanwhile, there exists an $M>0$ such that $|\lambda  z\cdot w - f(w)|<M$ for all $w\in \sn$. Therefore, there exists a $\delta>0$, such that 
\[ t (\lambda  z\cdot w - f(w)) <\delta\cdot M < c_0 \le  h_K(w) - x\cdot w, \quad \forall w\in \sn\setminus N_\varepsilon,  \forall t\in (0,\delta). \]	
Combining the two inequalities above, we obtain \eqref{varlem-s1}, and hence 
\[ x+ \lambda t z \in K_t, \qquad \forall t \in (0, \delta). \]
Then we have 
\[ \frac{h_{K_t}(v)- h_K(v)}t \ge \lambda z\cdot v = \lambda f(v), \qquad \forall t \in (0, \delta).\]
The opposite  inequality is trivial.
\vskip 3pt
\noindent{\it Step 2.}  Consider the general case: without the positive assumption on $f$. 
Since $f, h_K \in \Fm(K) \subset  C(\sn)$, there exists  $c>0$ such that 
$(f + ch_K)  >0$ on $\sn$.
Denote $f_1= f + ch_K$, and let $\bar K_t$   be the Wulff shape generated by $h_K+tf_1$. 
By Step 1, there exists $\delta>0$ such that  
\[\lambda f_1(v) \le   \frac{h_{\bar K_t}(v)-h_K(v)}t \le  f_1(v), \qquad \forall t\in (0,\delta).\]
Clearly, 
\[ \bar K_t = ctK + K_t. \] 
Therefore, for sufficiently small $t>0$, we have 
\[\lambda f (v) + c(\lambda -1)h_K(v) \le   \frac{h_{  K_t}(v)-h_K(v)}t \le  f (v).\]
\vskip 3pt
\noindent{\it  Step 3.} Now,  for every $\lambda\in(0,1)$, we have 
\[ \liminf_{t\to0^+} \frac{h_{  K_t}(v)-h_K(v)}t  \ge \lambda f (v) + c(\lambda -1)h_K(v),\]
and 
\[ \limsup_{t\to0^+} \frac{h_{  K_t}(v)-h_K(v)}t  \le f(v),\]
where $c$ depends only on $K$ and $f$. 
Since $\lambda\in(0,1)$ is arbitrary (and independent of $c$), we have
\[ \limsup_{t\to0^+} \frac{h_{  K_t}(v)-h_K(v)}t  \le f(v) \le \liminf_{t\to0^+} \frac{h_{  K_t}(v)-h_K(v)}t.\]
Therefore,  
\[\lim_{t\to0^+} \frac{h_{  K_t}(v)-h_K(v)}t = f(v). \]
Replacing $f$ with $-f$,  we  obtain
\[\lim_{t\to0^-} \frac{h_{  K_t}(v)-h_K(v)}t = f(v). \]
This completes the proof. 
\end{proof}

The following  lemma is elementary  in real analysis, and we will use it several times in different sections. 

\begin{lemma}\label{d.converge.g} 
Let $(\mu_i)_{i\ge 1}$ be  a sequence of finite spherical Borel measures that converges to $\mu$ weakly as $i\to \infty$. Suppose $(g_i)_{i\ge1}$ is an increasing sequence in $C(\sn)$   that  converges   to  
$g:\sn \to \tr $    as $i\to \infty$, for $\mu$-a.e. $v\in \sn$.
Then  
\[ \liminf_{i\to \infty}  \int_{\sn} g_i(v) d\mu_i(v)  \ge  \int_{\sn} g(v) d\mu(v) . \]
\end{lemma}

\begin{proof}  
  Since for each $k$, $g_i\ge g_k$ when $i\ge k$, we have
\[ \liminf_{i\to\infty} \int_{\sn} g_i d\mu_i \ge  \lim_{i\to\infty} \int_{\sn} g_k d\mu_i = \int_{\sn} g_k d\mu. \]
Taking $k\to \infty$ and using the monotone convergence theorem, we obtain the desired result. 
 \end{proof}

The following  lemma frequently  appears in many different papers, which states that $K_t$  is a concave family. We repeat its proof for completeness. 

\begin{lemma} \label{l:concavefam} Let $K\in \kn$, and let $ f: \sn \to \tr$ be a bounded function. Let $K_t$, $t\in I$, be  a family of  Wulff shapes given by 
\[ K_t = \lf\{ x\in \rn : x\cdot v \le   h_K(v) + t   f(v), ~ \forall v \in \SP(K) \cup \SP(K)^\perp \rt\},\]
where $I$ is an interval such that   $K_t $ is nonempty for all $t\in I$.  
Then
\be \label{concavefamily}  K_{(1-\lambda){t_1}+\lambda t_2} \supset (1-\lambda) K_{t_1} + \lambda K_{t_2}, \quad \forall t_1,t_2\in I,~ \forall \lambda\in[0,1]. \ee	
Consequently, $t\mapsto h_{K_t}(v)$ is concave, and for each $v\in \sn$,
\[\frac{h_{K_t}(v)- h_K(v)}t\text{~ is decreasing in}~ t. \]
\end{lemma}

\begin{proof} 
If $x_1\in K_{t_1}$ and $x_2\in K_{t_2}$, then for all $v \in \SP(K) \cup \SP(K)^\perp $,
 \begin{align*}
\left((1-\lambda)x_1 + \lambda x_2 \right)\cdot v  
& \le (1-\lambda) \left( h_K(v)+t_1 f(v)\right)+ \lambda  \left( h_K(v)+t_2 f(v)\right)\\
& = h_K(v) + 	\left( (1-\lambda)t_1+\lambda t_2\right) f(v), 
 \end{align*}    
which means that $(1-\lambda)x_1 + \lambda x_2 \in K_{(1-\lambda)K_{t_1}+\lambda K_{t_2}}$.

Therefore, \eqref{concavefamily} follows, and hence
$t \mapsto h_{K_t}(v)$ is concave on $I$. The second assertion follows immediately. 	
\end{proof}
    
Now we are able to establish our  variation formula for mixed volumes of all orders.

\begin{proof}[\bf Proof of Theorem \ref{thmA}] \label{pf:thA}
By   Lemma \ref{keepdim}, $K_t\in \kn_{m+1}$
 for sufficiently small $t$.  Without loss of generality, we assume $K\in \kn_n$, and otherwise we replace $f$ by 
 \[f(P_Vv)+ z_0\cdot v\]
 which appears in the proof of  Lemma \ref{keepdim}.
 
	Since the mixed volume is symmetric in its arguments, we have
\be\begin{aligned} \label{eq-diffWm}
&\frac 1t\Big(V(K_t[m+1],{\bm L}) - V(K[m+1],{\bm L})\Big)\\
		=&\frac1{t}\sum_{l=0}^{m} \left(  V(K_t[m+1-l],K[l],\bm L) - V(K_t[m-l],K[l+1],\bm L) \right) \\
		=&  \frac1{n}\sum_{l=0}^{m}  \int_{\sn}   \lf (\frac{h_{K_t}(v) - h_K(v)}t  \rt)  \, dS(K_t [m-l], K[l], {\bm L}; v)  .  
	\end{aligned}\ee  
By Lemma \ref{l:concavefam},
\[\frac{h_{K_t}-h_K}t   \qquad \text{is decreasing in}~ t\in (-\delta,\delta).\] 
Then by   Lemma \ref{a.e.converge}  and \eqref{spt-mix}, for $S(K[m],\bm L; \cdot)$-a.e. $v\in \sn$,
\[\frac{h_{K_t}-h_K}t \to f(v)  \qquad \text{ increasingly as} ~ t\downarrow0^+,\]
and 
\[  -\frac{h_{K_t}-h_K}t \to - f(v)  \qquad \text{ increasingly as} ~ t\uparrow0^-.\]

Note that	$S(K_t [m-l], K[l], \bm L; \cdot)$ converges to $S(K[m],\bm L;\cdot)$ weakly, for all $l\in \{0,1,...,m\}$. Thus, 
by \eqref{eq-diffWm}, Lemma \ref{d.converge.g}, and Lemma \ref{a.e.converge},  we have 
		\[\begin{aligned}
\liminf_{t\to0^+}   \frac{V(K_t[m+1],{\bm L}) - V(K[m+1],{\bm L})}t
\ge &   \frac{m+1}n \int_{\sn} f(v) dS(K[m],\bm L;v)\\
\ge& \limsup_{t\to0^-}   \frac{V(K_t[m+1],{\bm L}) - V(K[m+1],{\bm L})}t.\end{aligned}
\]	
On the other hand, since $h_{K_t} - h_K \le tf$, 
by \eqref{eq-diffWm} again, we obtain
	\[\begin{aligned}
\limsup_{t\to0^+}   \frac{V(K_t[m+1],{\bm L}) - V(K[m+1],{\bm L})}t
\le &    \frac{m+1}n \int_{\sn} f(v) dS(K[m],\bm L;v)\\ 
\le& \liminf_{t\to0^-}  \frac{V(K_t[m+1],{\bm L}) - V(K[m+1],{\bm L})}t.
\end{aligned}
\]	
Thus the conclusion follows. When $\bm L = B^n[d-m]$, we obtain the variation formula for the quermassintegral $W_{d-m}(\cdot )$.
\end{proof}

With  Theorem \ref{thmA} in hand, we now establish the weak solution to the mixed Christoffel--Minkowski problem in the sense of \eqref{def-mcmpweak1}. 
This  is a direct extension of Aleksandrov's solution to the classical Minkowski problem.   

\begin{theorem} \label{B.1-weak}
	Let  $L_1,...,L_{d-m} \in \kn_n$.	Let $\mu$ be a finite Borel measure on $\sn$ that is not concentrated in any great subsphere and satisfies
	\[ \int_{\sn} v \p d\mu(v) = 0.\] 
Then the mixed Christoffel--Minkowski problem \eqref{mcmp-measure} admits a weak solution $K\in \kn_{m+1}$ in the sense of \eqref{def-mcmpweak1}. 
\end{theorem}

\begin{proof} 
For $K\in \kn_{m+1} $, denote 
\[\Psi(K) =  \log \int_{\sn} h_K d\mu  -\frac1{m+1}\log V(K[m+1],\bm L).  \]
Observe that  
$\Psi(\cdot)$
is $0$-homogeneous  and  translation invariant on $\kn_{m+1}$. The  translation invariance follows from  $h_{K+x_0}(v) = x_0\cdot v+ h_K(v)$ and 
$\int_{\sn} vd\mu(v) = 0$. 

Let $(K_i)_{i\ge 1}$ be a minimizing sequence in $\kn_{m+1}$ of the following minimization problem
\be \label{min-problem}  \inf \left\{ \Psi(K)  :  K\in \kn_{m+1}   \right \}, \ee
satisfying that $o \in K_i$ and 
\be \label{eq-reqB} \int_{\sn} h_{K_i} d\mu = nV(K_i[m+1],\bm L). \ee
The requirement \eqref{eq-reqB} is reasonable, because of the following: 
\begin{itemize} 
	\item[(1)]    $V(K_i[m+1],\bm L) >0$ for all $K_i \in \kn_{m+1}$. 
		\item[(2)] Denote $R_i = \sup_{x\in K_i} > 0$, and let $u_i \in \sn$ be such that $R_i u_i \in K_i$.    Since $\mu$ is not concentrated in any great subsphere, there exists  $c_0>0$ such that  
	\[ \int_{\sn} h_{K_i} d\mu \ge \int_{\sn} (R_iu_i\cdot v)_+ d\mu(v) \ge c_0 R_i > 0.\] 
\item[(3)] The left-hand side of \eqref{eq-reqB} is $1$-homogeneous and the right-hand side  is $(m+1)$-homogeneous with $m+1\ge 2$. 
\end{itemize}

Since $(K_i)_{i\ge 1}$ is a minimizing sequence, by \eqref{eq-reqB} and  (2), we have
\[ \Psi(B) \ge \Psi(K_i) = \frac m{m+1} \log \int_{\sn}h_{K_i} d\mu + n\log n \ge \frac m{m+1} \log (c_0 R_i)  + n\log n.\] 
Therefore $(R_i)_{i\ge 1}$ is bounded, and there exists  $K\in \kn$ such that a subsequence of $(K_i)_{i\ge1}$ converges to 
$K$ as $i\to \infty$. For convenience, we still denote this subsequence by $(K_i)_{i\ge 1}$. 
If $\dim K < m+1,$ then 
\[ V(K_i[m+1],\bm L) \to 0,  \qquad {\rm as}~ i\to \infty,\]
which together with   \eqref{eq-reqB}  
contradicts the assumption that $(K_i)_{i\ge1}$ is a minimizing sequence. 
Thus $K$ belongs to  $\kn_{m+1}$ and   is a minimizer. 
Let  
\[\psi(t) =  \log \int_{\sn} (h_K+tf) d\mu  -\frac1{m+1}\log V(K_t[m+1],\bm L),  \]
where $K_t$ is the Wulff shape generated by $h_K+tf$. Since  $h_{K_t} \le h_{K_0}+tf$, we have
\[\psi(0) =  \Psi(K) \le \Psi(K_t) \le \psi (t). \]
Applying the structural variation formula (Theorem \ref{thmA}), we obtain 
\[ 0 = \frac d{dt}\Big|_{t=0} \psi(t) = \frac1{ \int_{\sn} h_{K} d\mu}\int_{\sn} f(v) d\mu(v) - \frac{1}{nV(K[m+1],\bm L)}\int_{\sn} f(v) dS(K[m],\bm L;v), \]
for all $f\in \Fm(K).$  By \eqref{eq-reqB} again we have $\int_{\sn} h_{K} d\mu = nV(K[m+1],\bm L),$ and hence \[\int_{\sn} f(v) d\mu(v) = \int_{\sn} f(v)  dS(K[m],\bm L;v). \]
Thus $K$ is a weak solution in the sense of \eqref{def-mcmpweak1}. 
\end{proof}

We end this section by the following remarks about the meanings of the  ``weak solution".
  
\begin{rema} \label{r-weak} \hspace{\fill}
{ \small 
\begin{itemize}
\item[{\bf(1)}] 
In the $m=d$ case, $\mathcal F_{d}^S(K) = C(\sn)$ always holds, and hence Theorem A and   B are exactly the classical Aleksandrov's variation formula and   solution to the classical Minkowski problem. In this way, Theorem A and B are the natural  extensions of Aleksandrov's ``weak solutions".  

\item[{\bf(2)}] The class $\kn_{m+1}$ can be viewed as a  ``stratified manifold"  of infinite dimension, whose ``tangent space" at each  $K\in \kn_{m+1}$ is understood as $\Fm(K)$. This tangent space are   all the ``directions" so that the  functional $K\mapsto V(K[m+1], \bm L)$ is ``Aleksandrov-differentiable". 
When $m=d$, the `tangent spaces"  for all $K\in \kn_n$ are always isometric to  $C(\sn)$.

\item[{\bf(3)}] The set of all finite Borel measures $\mu$ satisfying that $K$ is a weak  solution of $\mu = S_m(K,\cdot)$, in the sense of \eqref{def-cmpweak0}, is   a convex subset of the convex cone
consisting of all finite spherical Borel measures. Denote this set by $\SmK$. Then, $K$ is a weak solution if and only if
\[ \mu \in \SmK .\]
When $m=d$, it always holds that $\mathcal S_d(K) = \{S_d(K,\cdot)\}$. Generally, the classical mixed $m$-area measure $S_m(K,\cdot)$ is  a basic element of $\SmK$, however, there are  other elements that still have geometric meanings. See (5).
 
\item[{\bf(4)}] If $\partial K = \partial_d K$, or equivalently, each normal cone is $1$-dimensional, then $\Fm(K) = C(\sn)$ and $\SmK$ also has only one element $S_m(K,\cdot)$. This suggests one way to find classical solutions. 
\end{itemize}}  \end{rema}

 \section{Complete decomposition of $\hn\llcorner_{\nor K}$ and measure representations} \label{sec7}
 
The first aim of this section is to establish following complete  representation of the measure $\hn\llcorner_{\nor K}$.  Then we establish the normal bundle representation of the mixed area measure $S(K[m+1],\bm L)$ when $L_1,...,L_{d-m}$ are of class $C^{2,+}$.  
These finally   help to understand the full structure of our weak solution.  

\subsection{Complete decomposition of of $\hn\llcorner_{\nor K}$} 

\begin{theorem}\label{thm-full-rep-nb}
There exist finite Borel measures $\wt M_j$ on $\partial_jK$ and positive Borel functions $\wt q_j$ such that
\be\label{eq-nb-repznt}
\tH^d(\beta)=\sum_{j=0}^d\int_{\partial_jK}\int_{\Nu_K(x)}
1_\beta(x,v)\wt q_j(x,v)\,d\tH^{d-j}(v)\p d\wt M_j(x)
\ee
for every Borel $\beta\subset\nor K$.
\end{theorem}

\begin{rema}\label{Hug'shelp} $\hfill$
\begin{itemize}
	\item[(1)] The proof of Theorem \ref{thm-full-rep-nb} in the main body of the current manuscrit  is based on a result of Caravenna and Daneri \cite[Theorem 3.3]{CD10}. 	The author thanks Daniel Hug for bringing their results into his attention, and mentioning that it might lead to what he needed in this paper. 
	\item[(2)] The author also gave an independent direct proof of Theorem \ref{thm-full-rep-nb}, and this proof is now placed in the Appendix. The crucial part was Lemmas  \ref{cpt-area0} and \ref{cpt-area1}, which the author called ``replacing simplicity with complexity", to compute trapezoid-like sets. The author thanks Changhua Jiao, a PhD student in Tsinghua University, for very useful early discussions in the beginning of this year. 
	\end{itemize}
 
 \end{rema}

\begin{theorem}\cite[Theorem 3.3  $\&$ Theorem 2.3]{CD10} \label{thm-CD3.3}Let $f\in C^1(\rn)$ be convex, and $E\subset \rn$ be a measurable set with $\tL^n(E) < \infty$.  The following holds: 
\begin{itemize}
	\item[(1)] There exists a family of  probability measures $\{\mu_x \}_{x \in\im\nabla f}$  on $\rn$ such that
\be \label{t-3.3-1}
(\tL^n\llcorner_E)
\lf(B\cap(\nabla f)^{-1}(A)\rt) = \int_A \mu_x(B)\,
d\lf((\nabla f)_\#(\tL^n\llcorner_E)\rt)(x),
~ {\rm for~ Borel}~  A,B\subset\rn.
\ee
\item[(2)] Denote $F_x = (\nabla f)^{-1}(x) =  \{ y \in \rn : \nabla f(y)= x \}.$ Then,
for $(\nabla f)_\#(\tL^n\llcorner_E)$-a.e.
$y\in\im\nabla f$, with $k=\dim F_y$, 
\be \label{thm3.3-equi}
\mu_y\ll\tH^k\llcorner_{(F_y\cap E)}
\qquad\text{and}\qquad
\tH^k\llcorner_{(F_y \cap E)}\ll\mu_y.
\ee
\end{itemize}
\end{theorem}
Note that (2) of Theorem \ref{thm-CD3.3} implies that there exists positive $\wt q_j(x,\cdot)$ such that  
\[d\mu_x(z) = \wt q_j(x,z) d\tH^{n-j}(z),\]
when $\dim F_x = n-j$ for $j=0,...,n$.

\begin{proof}[Proof of Theorem \ref{thm-full-rep-nb} by using Theorem \ref{thm-CD3.3}]
Let $E = (K + B^n)\setminus K$, $A = \partial K$, and 
\[f (z) = \frac{|z|^2- d_K(z)^2 }{2} = \sup\lf\{ z\cdot x - \frac{|x|^2}2 : x\in K \rt\}. \]
Then $f$ is convex. Moreover,   $f$ belongs to $C^1(\rn)$ (see  Section \ref{sec-pre1}), and 
\[ \nabla f(z) =   P_K(z).  \]
It follows that
\[ F_x = x+ N(K,x), \qquad {\rm for}~ x\in \partial K = A, \]
and 
\be \label{FxjiaoE} F_x \cap E = \{ x + rv :  v\in \Nu_K(x), r\in (0,1]\}. \ee
Denote 
\[M = (\nabla f)_\#(\tL^n\llcorner_E).\] 
Let $\omega \subset \nor K$ be a Borel set, and denote
\be\label{e;B-nork}  B_\omega = \{ x+tv:  (x,v)\in \omega, t\in (0,1]\}.\ee 
Then, by Theorem \ref{thm-CD3.3} and the remark afterwards, there exist positive $\wt q_j(x,\cdot)$ for $j=0,...,n$, such that  
\be \label{e:appCd3.3} \tL^n(B_\omega) = \sum_{j=0}^d \int_{\partial_jK} \int_{F_x\cap E} 1_{\omega}(x,v) \p   q_j(x,z) \p  d\tH^{n-j}(z) \p  dM(x). \ee 
By \eqref{FxjiaoE} and applying the spherical coordinates $z=x+rv$, we have
\[ \int_{F_x\cap E} = \int_{\Nu_K(x)} 1_{\omega}(x,v)\int_0^1   q_j(x,x+rv)\p r^{d-j}\p  dr\p d\tH^{d-j}(v)  \] 
By \eqref{e;B-nork} and applying the coarea formula (see Z\"ahle \cite{zahle86}), we have
\[\tL^n(B_\omega) = \int_{\nor K}\int_{0}^1 1_{\omega}(x,v)\p \apJ_d g(x,v,t) \p dt \p d\hn(x,v),\]
where $g(x,v,t) = x+tv$. Moreover,  for each $t\in (0,1]$, and for $\hn$-a.e. $(x,v) \in \nor K$, 
\[\apJ_d g(x,v,t) = \prod_{i=1}^d\frac{1+tk_i(x,v)}{\sqrt{1+k_i(x,v)^2}} = \sum_{j=0}^d t^j \p \wt S_j(x,v) > 0. \]
Denote  
\[\wt q_j(x,v) = \frac{\int_0^1 q_j(x,x+rv) r^{d-j}\p dr}{\int_0^1 \apJ_d g(x,v,t) \p dt}.\]
Then, by \eqref{e;B-nork}, and by the standard way to make the change of variable, we obtain the desired formula \eqref{eq-nb-repznt}, where $\wt M_j = M \llcorner_{\partial_j K}$. 
\end{proof}

 The following corollary follows directly from \eqref{eq-nb-repznt} and the definition of the area measure.
\begin{corollary} 
	\label{cor7.1} 
	Let $K\in \kn$.   It holds that
	\be\label{e-cor7.0}\tH^d \lf(\lf \{ (x,v)\in \nor K: v\in \rbd \Nu_K(x)   \rt\}\rt)  = 0.\ee
 \end{corollary}

\subsection{Representation of the mixed area measure} \label{subsec-4.2} $\hfill$ 
\vskip 5pt 

Let $L_1,...,L_{d-m} \in \kn_n$ be of class $C^{2,+}$. 
Let $i=1,...,d$, and $a_i(x,v)$,  $b_i (x,v)$ be given by \eqref{zl-basis}.  
Define the  map  
$Q(x,v) : v^\perp \to \aptan(\nor K, (x,v))$ by
\[Q(x,v) b_i(x,v) = a_i(x,v) = \lf( \frac{r_i(x,v)}{\sqrt{1+r_i(x,v)^2}}b_i(x,v), \frac{1}{\sqrt{1+r_i(x,v)^2}} b_i(x,v)\rt).\]
Define 
$ P_1(x,v),  P_2(x,v): v^\perp \to v^\perp $
by 
\[ P_1= \ap D\pi_1\circ Q \qquad  {\rm and}  \qquad  P_1= \ap D\pi_2\circ Q.\] More precisely, for $i=1,...,d$,  
\[   P_1(x,v) \p  b_i(x,v)  = \frac{r_i(x,v)}{\sqrt{1+r_i(x,v)^2}}b_i(x,v) \quad {\rm and} \quad P_2(x,v)  \p  b_i(x,v) = \frac{1}{\sqrt{1+r_i(x,v)^2}}b_i(x,v).\]
Denote $h_i = h_{L_i}$ and
\be \label{def-wtskml}\wt S_{K[m],{\bm L}}(x,v)=  D_{v^\perp} (P_1[m], D^2h_1P_2,\ldots,D^2h_{d-m	}P_2)(x,v).\ee 
Clearly,  by the relationship between $D^2h_K(v)$ and the generalized curvature radii (see Section \ref{sub2.4}),
when $r_1(x,v)<\infty$, 
\be \label {skml*jd2} S_{K[m],{\bm L}}(v) = D_{v^\perp }\big (D^2h_K(v)[m], \bm A(v)\big) = \frac{\wt S_{K[m],{\bm L}}(x,v)}{\apJ_d \pi_2(x,v)},\ee 
where we recall that $\bm A = (D^2h_{L_1},...,D^2h_{L_{d-m}})$.

\begin{lemma}\label{lem-mix-nbrep} Let $L_1,...,L_{d-m} \in \kn_n$ be of class $C^{2,+}$. For $K\in \kn$ and Borel $\omega \subset \sn$, we have
\be \label{nor-skml}  S(K[m],{\bm L};\omega)
  =\int_{\nor K} 1_\omega(v)\p  \wt S_{K[m],{\bm L}}(x,v ) \p  d\tH^d(x,v). \ee
 % Consequently, 	\be\label{e-cor-7.1}S \Big ( K[m], \bm L; \bigcup_{x\in \partial_j K} \rbd \Nu_K(x)  \Big ) = 0.\ee
\end{lemma} 

\begin{proof}    
Let $t_1,...,t_{d-m}>0$, and  $G : \nor K \to \partial (K+t_1L_1+\cdots + t_{d-m}L_{d-m})$ be given by
\[G(x,v) = x+ t_1 Dh_1(v) + \cdots + t_{d-m} Dh_{d-m}(v).\] 
Then $G$ is Lipschitzian. In fact, for $(x,v), (x',v') \in \nor K$, 
\[\begin{aligned}
	&\lf|\lf(x+ \sum_{i=1}^{d-m}t_iDh_i(v)\rt) - \lf(x'+ \sum_{i=1}^{d-m}t_iDh_i(v')\rt)\rt|\\
\le & |x-x'| + \sum_{i=1}^{d-m}t_i|Dh_i(v)  - Dh_i(v') | \le C(|(x,v)-(x',v')|,
\end{aligned}  \]
where $C = \max\{1, t_i\|D^2h_i\|_\infty \}$.

Then by the definition of the surface area measure, and  the coarea formula, we have
\[\begin{aligned}
& S_d( K+t_1L_1\cdots+t_{d-m}L_{d-m},\omega)	\\
=& \,  \hn\lf((\nu_{K+t_1L_1+\cdots+t_{d-m}L_{d-m}})^{-1}(\omega) \rt)\\
=& \int_{\nor K} 1_\omega(v) \p  \apJ_d G(x,v) \p d\hn(x,v)  \\
=& \int_{\nor K} 1_\omega(v) \p   \lf\|\bigwedge\nolimits^d\Big (\ap D\pi_1(x,v) + \sum_{i=1}^{d-m} t_i D^2h_i\circ \ap D\pi_2(x,v)\Big) \rt\|   \p d\hn(x,v)  
\end{aligned}   \]

Let $a_1,...,a_d$ be the orthonormal basis of $\aptan(\nor K,(x,v))$ given by \eqref{zl-basis}. Then, by the definitions of $P_1, P_2$, the Jacobian in the last term of the above equation is equal to 
\[\begin{aligned}
	 &\lf | \lf(\frac{r_1}{\sqrt{1+r_1^2}}b_1 + \frac{1}{\sqrt{1+r_1^2}} \sum_{i=1}^{d-m} t_i D^2h_i \p [b_1]\rt) \bigwedge \cdots \bigwedge \lf(\frac{r_d}{\sqrt{1+r_d^2}}b_d + \frac{1}{\sqrt{1+r_d^2}} \sum_{i=1}^{d-m} t_i D^2h_i \p [b_d]\rt) \rt| \\
	= & \lf | \lf( \Big(P_1 +   \sum_{i=1}^{d-m} t_i D^2h_i \circ P_2 \Big )  [b_1]\rt) \bigwedge \cdots \bigwedge  \lf( \Big(P_1 +   \sum_{i=1}^{d-m} t_i D^2h_i \circ P_2 \Big )  [b_{d}]\rt)\rt| \\
	=& \det  \Big(P_1 +   \sum_{i=1}^{d-m} t_i D^2h_i \circ P_2 \Big ).
\end{aligned}  \]
Then by the definition of the mixed discriminant, the above equation is equal to
\[\sum_{k=0}^d\sum_{|\alpha|=d-k} t_{1}^{\alpha_1}\cdots t_{d-m}^{\alpha_{d-m}} \frac{d!}{k!\alpha_1!\cdots,\alpha_{d-m}!} D_{v^\perp}(P_1[k], D^2h_1P_2[\alpha_1],\cdots,D^2h_{d-m}P_2[\alpha_{d-m}]),   \]  
where $\alpha = (\alpha_1,...,\alpha_{d-m})$. 
 Comparing with the coefficients of $t_1\cdots t_{d-m}$ in \eqref{def-gc-mmt-mix}, we  obtain the  desired formula.  
\end{proof}

\section{Strengthening of the variation formula}\label{sec-strvar}

In this section, we extend the   variation formula in Section \ref{sec-var-weak} to a general setting: Proposition \ref{+.converge}.   
It will be much useful to explore  properties of the  weak solution including an integral identity, see \eqref{eq-c2-smcm} in Corollary \ref{ineq-NuKX1}. 
In Section \ref{sec-mcmp}, this integral identity is applied 
to improve weak solutions to the  classical one. 

Denote by $\Fm^+(K)$ the class of positively 1-homogeneous, nonnegative, bounded, and lower semi-continuous (l.s.c.)  functions on  $\rn$ that are convex on each $N(K,x)$: 
\be \label{def-fm+}
\begin{aligned}
 \Fm^+(K) = \Bigg\{f : \rn \to [0,\infty)  ~\Big|  ~   & f(\lambda y) = \lambda f(y), \quad \text{for all}~ \lambda >0,\\
 &\quad  f \text{~is l.s.c. and bounded from above, }  \\
& \qquad  f(\cdot) ~ \text{is convex on}~N(K,x),~ \forall x\in \bigcup_{j=m}^{d} \partial_j K\Bigg\}.	
\end{aligned}
 \ee

\subsection{One-sided structural variational formula}\

\vskip 5pt 
The following can be viewed as a stronger version of Lemma \ref{a.e.converge}.

\begin{lemma}\label{a.e.var+} 
Let $K\in \kn_{m+1}$ and $f\in \Fm^+(K)$. 
Let $K_t, {t \ge 0}$, denote the family of  Wulff shapes 
	\[ K_t=\{ x \in \rn: x \cdot v \le  h_K(v) +  t f(v)~ \text{ for all } v\in \sn \}. \] 
Then for each $x\in \partial_j K$ with $j\ge m$, and for every $v\in \rint \Nu_K(x)$, we have  
\be\label{eq-a.e.c.+} 
\frac{d}{dt}\Big|_{t=0^+} h_{K_t}(v) =   f(v). 
\ee	
Consequently,    \eqref{eq-a.e.c.+}  holds  for  $S(K[m],\bm L;\cdot)$-a.e.  $v\in \sn$,  for arbitrary $L_1,...,L_{d-m}\in \kn$.  
\end{lemma}

\begin{proof}  
Assume without loss of generality that $o\in \rint K$. Denote $V=\aff K$ and  $k=\dim V$. Clearly, $V$ is a linear subspace under the assumption. 

 Since $f\ge 0$, $K_t$   belongs to $\kn_{m+1}$ for all $t\ge 0$.  The proof proceeds similarly to that of Lemma \ref{a.e.converge}; we only emphasize the necessary new steps. 

  \vskip 3pt
  
 \noindent{\it Step 1.} Assume $f  > 0$ on  $\sn$. 	In this case, we will show that for each   $\lambda \in (0,1)$, there exists a $\delta>0$ (depending on $\lambda, x, v, f, K$) such that
 \be\label{step1pl}  \lambda   f(v) \le   \frac{h_{K_t}(v)-h_K(v)}t \le  f(v),\ee
for all $t\in (0,\delta)$.	

 Since $v \in \rint N(K,x)$ and   $ f|_{N(K,x)}$ is convex,  we have   $\partial f|_{N(K,x)} (v) \ne \emptyset$. 
Let $ z_0 \in \rint  \partial f|_{N(K,x)} (v)  $. Then  
\[  z_0\cdot v =   f|_{N(K,x)} >0,\qquad {\rm and} \qquad     z_0\cdot w \le   f|_{N(K,x)}(w), \quad \forall w\in  \Nu_K(x).\]
Since $ f > 0$ and $\lambda \in (0,1)$, 
   we always have
\[ \lambda (z_0\cdot w) < f(w),  \qquad \forall w\in \Nu_K(x).\] 
Since $f$ is l.s.c. and   $\Nu_K(x)$   is compact, 
there exists a (relatively open) neighborhood $N_\varepsilon\subset \sn$ of $ \Nu_K(x)$, such that 
\be \label{eq-4.1}  \lambda \p  z_0\cdot w <   f(w), \qquad  \forall w\in N_\varepsilon. \ee   

Note that $V^\perp\subset N(K,x)$, and $h_K(w) - x\cdot w >0 $ on the compact set $\sn \setminus N_\varepsilon$. There exists a $c_0>0$, such that $h_K(w) - x\cdot w \ge c_0$ for all $w\in \sn \setminus N_\varepsilon$. Meanwhile, since $f $ is   bounded, 
there exists an $M>0$ such that $|\lambda  z_0\cdot w - f(w)|<M$ for all $w \in \sn$.   
Then   there exists a $\delta>0$  such that 
\[ t (\lambda  z_0\cdot w - f(w)) <\delta\cdot M  < c_0 \le  h_K(w) - x\cdot w, \quad \forall w \in \sn \setminus N_\varepsilon, \p  \forall t\in (0,\delta). \]	
This together with \eqref{eq-4.1} implies that $(x+\lambda t z_0) \cdot w \le h_K(w) + tf(w)$ for all $w \in \sn$, which means  
\[ x+ \lambda t z_0 \in K_t, \qquad \forall t \in (0, \delta),\] 
and  \eqref{step1pl}  follows immediately. 

  \vskip 3pt
  
 \noindent{\it Step 2.}  
Let $ f_1 = f+h_B$, where $B$ is the unit ball. Then $f_1= f+1>0$ on $\sn$, and $f_1$   still belongs to $\Fm^+(K)$. Denote by $\bar K_t$ the Wulff-shape generated by $h_K+tf_1$. By Step 1,   for each   $\lambda \in (0,1)$ there exists $\delta>0$ such that  
\[\lambda f_1(x,v) \le   \frac{h_{\bar K_t}(v)-h_K(v)}t \le  f_1(x,v), \qquad \forall t\in (0,\delta).\]
Clearly, 
\[ \bar K_t =  tB + K_t. \] 
Therefore, by Step 1, for $t\in (0,\delta)$, we have 
\[\lambda f (x,v) +  \lambda -1  \le   \frac{h_{  K_t}(v)-h_K(v)}t \le  f (x,v).\]
By Lemma \ref{concavefamily} the limit $(h_{  K_t}(v)-h_K(v))/t$ exists as $t\to 0^+$. 
Letting $t \to 0^+$ and  $\lambda \to 1^-$,  
we obtain the desired result.  \end{proof}

\begin{rema} 
{
Lemma \ref{a.e.var+} strengthens Lemma  \ref{a.e.converge} at least when $K\in \kn_n$ with $o\in \Int K$. This is because that $f\in \Fm(K)$ implies   there exists $c>0$ such that both $f+ch_K$ and $-f+ch_K$ belong to $\Fm^+(K)$. }
\end{rema}

Now we derive a 
one-sided variation formula, 
which is very much useful in investigating the weak solution, and also naturally generalizes the classical one: 
\[\frac{d}{dt}\bigg|_{t=0^+} V(K_t[m+1],{\bm L}) = \frac{m+1}n\int_{\sn} h_L(v) \p  dS(K[m],{\bm L}; v).   \]

 \begin{proposition}
 \label{+.converge} 
Let $K\in \kn_{m+1}$  and   $  f\in \Fm^+(K)$. Denote by $K_t, t\ge 0$, the Wullf shape generated by $h_K+t f$.  Then 
	\be \label{e-oneside-mix} \frac{d}{dt}\Big|_{t=0^+} V(K_t[m+1],{\bm L}) = \frac{m+1}n\int_{\sn} g(v)\p  dS(K[m],{\bm L}; v).\ee
	In particular, 
	\[ \lim_{t\to  0^+}  \frac{W_{d-m}(K_t) - W_{d-m}(K)}t  =   \frac{m+1}n\int_{\sn}  f(v) \p  dS_m(K,v). \]
 \end{proposition}

\begin{proof}  
Since $f\ge 0$, $K_t\in \kn_{m+1}$
 for all $t\ge 0$.  By \eqref{eq-diffWm} we have 
\be  \label{eq-diffWm+}
\frac{V(K_t[m],\bm L) - V(K[m],\bm L)}t 
		=   \sum_{l=0}^{m}\frac1{n}\left( \int_{\sn}   \frac{h_{  K_t}(v) - h_K(v)}t  \, dS(  K_t [m-l], K[l], \bm L; v)  \right).  \ee  
 By Lemmas \ref{l:concavefam}  and   \ref{a.e.var+}, and  \eqref{spt-mix},   for $S(K[m],\bm L; \cdot)$-a.e. $v\in \sn$,
\[\frac{h_{  K_t}(v)-h_K(v)}t \to   f(v)  \qquad \text{ increasingly as} ~ t\downarrow0^+.\]
Note that	$S(  K_t [m-l], K[l],  \bm L; \cdot)$ converges to $S(K[m],\bm L; \cdot)$ weakly, for all $l\in \{0,1,...,m\}$. 
Thus, 
by \eqref{eq-diffWm+}, Lemma \ref{d.converge.g}, and Lemma \ref{a.e.converge},  we have 
		\[\begin{aligned}
\liminf_{t\to0^+}  \frac1t\Big(V(K_t[m],\bm L) - V(K[m],\bm L)\Big) 
\ge     \frac{m+1}n \int_{\sn}   f(v) dS(K[m],\bm L;v). 
\end{aligned}
\]	
On the other hand, since $h_{  K_t} - h_K \le t  f$, 
by \eqref{eq-diffWm+} again, we obtain
	\[\begin{aligned}
\limsup_{t\to0^+}  \frac1t\Big(V(K_t[m],\bm L) - V(K[m],\bm L)\Big) 
\le     \frac{m+1}n \int_{\sn}   f(v) dS(K[m],\bm L;v).\end{aligned}
\]	
Thus the conclusion follows. When $\bm L = B^n[d-m]$, we obtain the one-sided variation formula for the quermassintegral $W_{d-m}(\cdot )$.
\end{proof}

To the end of this section, we derive the following

\begin{theorem}\label{thm-subsolution}
	Let $\mu$ be a finite Borel measure on $\sn$ with centroid at the origin. Suppose $K$ is the minimizer of the minimizing problem \eqref{min-problem} satisfying 
	\[ \frac1n\int_{\sn} h_K d\mu = V(K[m+1], \bm L). \]	
Then,	for every $f\in \Fm^+(K)$,
\[ \int_{\sn} f (v) \p  d\mu (v) \ge \int_{\sn} f \p  d S(K[m],\bm L;v). \]
In particular, if $\bm L = B^n[d-m]$, then
\[ \int_{\sn} f (v) \p d\mu (v) \ge \int_{\sn} f \,  d S_m(K,v). \]
	\end{theorem} 
 
\begin{proof}
For $t\ge 0$, let
\[ \psi(t) =  \log \left(\int_{\sn} (h_K+tf) \p d\mu\right) - \frac1{m+1}\log V(K_t[m+1], \bm L). \]
Since $h_K+tf \ge h_{K_t}$ and $K$ is the minimizer, we have 
$\psi(t) \ge \Psi(K_t)  \ge  \Psi(K) = \psi(0)$. By Proposition \ref{+.converge} and taking the right-side derivative, we obtain the desired inequality.
\end{proof}

\subsection{Integral identity} \label{sub5.2} \

\vskip 5pt 

Now we establish some integral identities of the weak solution.

\begin{lemma}\label{ap-lusc}
Suppose $K\in \kn_{m+1}$. Let $X\subset \partial K$ be a closed subset.   Then  there is a decreasing sequence of continuous functions $(f_{X,k})_{k\ge 1}$ in $\mathcal F_0^+(K)$ such that $0\le f_{X,k} \le h_K$, and 
	\[ \lim_{k\to\infty} f_{X,k}(v) = 1_{\Nu_K(X)}(v)\cdot h_K(v), \quad \forall v\in \sn.\]
	 \end{lemma}
Note that   $\partial K = K$ if $\dim K < n$.

\begin{proof}
Since $X\subset \partial K$ is closed,   $ \Nu_K(X) $ is also closed. Define 
\[f_{X,k}(v) := \left( (k+1) h_{X}(v) - k h_K(v)\right)_+. \]
Clearly, $0\le f_{X,k} \le h_K$.
Since $X$ is bounded, 
\[ h_{X}(v) = \sup \p  \{x\cdot v : x\in X\} \]
is continuous and  convex. If $v\in \Nu_K(z)$ for some $z\in \partial K$, then $h_K(v) = z\cdot v$, and we infer that   $f_{X,k}(v) = \left( (k+1) h_{X}(v) - k z\cdot v\right)_+$ is convex  on  $\Nu_K(z)$ for every $z\in \partial K$.   Therefore, $f_{X,k} \in \mathcal F_0^+(K)$. 
Since
\[(k+1) h_X(v)  -  kh_K(v) \le (i+1) h_X(v)  -  ih_K(v), \qquad \forall k\ge i, \]
the sequence $(f_{X,k})_{k\ge 1}$ is decreasing in $k$. 
Finally, if $v\in \Nu_K(X),$ then  
\[f_{X,k}(v) = \left( (k+1) h_{K}(v) - k h_K(v)\right)_+ = h_K(v); \]
and if $v\notin \Nu_K(X)$, there exists $z\notin X$ such that $h_K(v) = z\cdot v > h_{X}(v)$, which implies
\[\lim_{k\to\infty}f_{X,k}(v) = 0. \]
Therefore, 
\[\lim_{k\to\infty}f_{X,k}(v) = 1_{\Nu_K(X)}(v)\cdot h_K(v), \quad \forall v\in \sn.\]
This proves the conclusion.
\end{proof}

The following lemma regarding the area measure of   a lower dimensional convex body is due to Goodey--Kiderlen--Weil \cite[Theorem~6.2]{GKW}. Their result is applied here to obtain an   integral formula.

\begin{lemma} \label{lem-lowerdimsmK} \cite[Theorem~6.2]{GKW} 
Let $U\subset\mathbb R^n$ be an $l$-dimensional linear subspace,
where $  m  <  l<n$, and let $K\subset U$ be an $l$-dimensional convex body. 
Denote by $S_m^U(K,\cdot)$ the $m$th area measure of $K$
in $U$. Then, for every $f\in C(S^{d})$,
\be \label{eq-smKinV}
 \begin{aligned} 
 	\int_{\sn} f\,dS_m(K,\cdot )
 =  \frac{\binom{k-1}{m}}{\binom{d}{m}}
 \int_{S^{k-1}(U)}  &\int_{S^{d-k}(U^\perp)}\int_0^{\pi/2}
f(\cos\theta\p u+\sin\theta\p w) \\
   & \qquad \cdot    \cos^{k-m-1}\theta\,\sin^{d-k}\theta
 \p d\theta\p dw\p dS_m^U(K,u).
 \end{aligned}
\ee
\end{lemma}

The proof in \cite{GKW}   first considered polytopes and then took approximation. 
It can also be proved by using normal-bundle  
parametrizations and the generalized area formula to compute local parallel volumes in $U$ and $\rn$, 
respectively, and then comparing the coefficients in the local Steiner formulas. 
More explicitly, one may follow Z\"ahle's approach \cite{zahle86}, express the corresponding Jacobians in terms of generalized principal curvatures, 
and then use the fact that $k_i(x,v)=\infty$ for $ i\ge l$ at $\hn$-a.e. $(x,v)\in \nor K$.

\begin{lemma}
\label{thm:c1-dimK=n}
Let $\mu = \varphi \cdot \hn\llcorner_{\sn}$ with $\varphi \in L^\infty(\sn)$. Assume that $\mu$ has centroid at $o$ and is not concentrated on any great subsphere. Suppose $K\in \kn_{m+1}$ is the   weak solution to \eqref{mcmp-measure}  established in Theorem \ref{B.1-weak}. Then,
\begin{itemize}
\item[(1)]  $S (K[m],  {\bm L} ;\cdot )$ is concentrated on $\Omega^{d}$. More precisely, 
\[S \bigg(K[m],  {\bm L} ; \bigcup_{i=0}^{n-2}\Omega^i
\bigg) =0. \]
\item[(2)] $\dim K = n$. 		
\end{itemize}
\end{lemma}

\begin{proof} 
Let  $X\subset \partial K$ be a closed subset. By   Lemma \ref{ap-lusc}, there exists a decreasing sequence of functions $(f_{X,k})_{k\ge 1}$ in $\Fm^+(K)$ that converges to $1_{\Nu_K(X)}\cdot h_K$ point-wise and satisfies  
$0\le f_{X,k} \le h_K$. Applying Theorem \ref{thm-subsolution} for each $f_{X,k}$, we have 
\[ \int_{\sn}  f_{X,k}(v) \p dS(K[m],{\bm L};v)   \le \int_{\sn} f_{X,k}(v)\p \varphi(v) \p dv. \]
Then by the dominated convergence theorem, we obtain
\be \label{ineq-NuKX1} \int_{\Nu_K(X)} h_K(v)dS(K[m],{\bm L};v) \le \int_{\Nu_K(X)} h_K (v)\varphi(v) dv. \ee 
Claim:
\be \label{claim-extomegai} \Nu_K  \left ( \partial K \setminus \ext K\right ) = \bigcup_{i=0}^{n-2}\Omega^i.\ee  
In fact, if $v\in \Nu_K(x)$ and $x\in \partial K \setminus \ext K$, then $x \in \rint [x_1,x_2]$ with distinct $x_1,x_2\in \partial K$. Then $[x_1,x_2]\subset F(K,v)$, and hence $v\notin \Omega^{d}$. Conversely, if $\dim F(K,v)\ge 1$, then select an $x\in \rint F(K,v)$ and $x\notin \ext K$. Then  $x\cdot v= h_K(v)$, and hence $v\in  \Nu_K(\partial K\setminus \ext K)$.

Note that $\partial K\setminus \ext K$ is an $F_\sigma$ set. In fact, in Schneider \cite[p. 77]{S14} it was said that $\ext K$ is $G_\delta$.  
For completeness, we repeat the proof here. Define
\[X_i = \left\{ x \in \partial K: ~x = \frac{z_1+z_2}2, ~\text{for some}~ z_1,z_2\in \partial K ~ \text{and}~ |z_1-z_2| \ge \frac1i \right\}.\]
Then $X_i$ is the image of a continuous map on a compact subset of $\partial K \times \partial K$, and thus is compact too. Clearly $X_i$ is increasing in $i$. 
Since each point in $X_i$ is of the form $(z_1+z_2)/2$ with  $z_1\ne z_2$, it is of course not an extreme point. Conversely, if $x\in \partial K\setminus \ext K$, it can be written in the form of $(z_1+z_2)/2$ with  $z_1\ne z_2$, and hence it belongs to some $X_i$ for sufficiently large $i$. In summary, we have proved that $(X_i)_{i\ge 1}$ is an increasing sequence of closed subsets of $\partial K$ such that
\[\bigcup_{i=1}^{\infty} X_i =  \partial K\setminus \ext K.\] 
Then by   \eqref{claim-extomegai} we have
\[  \bigcup_{i=1}^\infty \Nu_K  \left (  X_i\right )  =  \Nu_K  \left ( \bigcup_{i=1}^\infty X_i\right ) = \bigcup_{i=0}^{n-2}\Omega^i. \] 
By this and \eqref{ineq-NuKX1}, and applying the monotone convergence theorem, we obtain 
\[ \begin{aligned}
	\int_{\bigcup_{i=0}^{n-2}\Omega^i}  h_K(v)dS(K[m],{\bm L};v) =& \lim_{i\to\infty} \int_{\Nu_K(X_i)} h_K(v)dS(K[m],{\bm L};v)\\
 \le& \lim_{i\to\infty} \int_{\Nu_K(X_i)} h_K (v)\varphi(v) dv =0.
\end{aligned} \] 
Since $S(K[m],{\bm L};\cdot)$ is translation invariant, and both of $S(K[m],{\bm L};\cdot)$ and $\varphi$ are of centroid $o$, we may assume $o \in \rint K$. 
Then 
$h_K$ is positive on $\sn\setminus (\aff K)^\perp$, and hence positive $S(K[m],{\bm L};\cdot)$-a.e.  This proves the assertion (1). 

Now we turn to proving (2).  Assume to the contrary that $ \dim K=  l < n$ and denote $U = \aff K$. Note that $U$ is a linear subspace since $o\in \rint K$.

Since the support functions of $L_1,...,L_{d-m}$ are of class $C^{2,+}$, there exists a   $\lambda_0>0$, such that 
\[D^2h_{i}(v) \ge \lambda_0 \p I_{v^\perp}, \qquad i=1,...,d-m.\]
Note that the mixed discriminant is monotone in each argument when restricting to positive semi-definite linear transforms, we have 
\be \label{skml>sm} \begin{aligned}
	\wt S_{K[m],{\bm L}}(x,v ) = & D_{v^\perp}\lf (P_1[m],  D^2h_1P_2 ,\ldots, D^2h_{d-m	}P_2 \rt)(x,v)\\
	   \ge &   {\lambda_0^{d-m}} \cdot D_{v^\perp}\lf (P_1[m], P_2 [d-m] \rt)(x,v) =  \lambda_0^{d-m}\cdot \wt S_m(x,v). 
\end{aligned}  \ee
Here we used a fact that 
\[D_{v^\perp}\lf (P_1[m],  D^2h_1P_2 ,\ldots, D^2h_{d-m	}P_2 \rt) = D_{v^\perp}\lf (P_1[m],  P_2^{1/2}D^2h_1P_2^{1/2} ,\ldots, P_2^{1/2}D^2h_{d-m	}P_2^{1/2}\rt).\]

Let $w_0 \in U^\perp\cap \sn $ and consider 
\[f_k(y) = ((w_0\cdot y)_+- kh_K(y))_+, \qquad \forall y\in \rn.\]
Similar to the proof of Lemma \ref{ap-lusc}, we see that $f_k \in \Fm^+(K)$. 

Since $o\in \rint K$, 
there exists $0<r_0<R_0$ such that 
\[ r_0 B_U \subset K \subset R_0B_U, \] 
where $B_U$ denotes the unit ball in $U$. Write  
\[   v= \cos\theta u+ \sin\theta w \in \sn, \qquad {\rm for} ~u\in U, w\in U^\perp,~\theta\in[0,\pi/2],\]
and take
\[ C_1=\min\left\{\frac12,\frac{1}{4R_0}\right\},
\qquad C_2=\frac1{r_0}.\]
Then   for every $k\ge1$,   we have
\[ \theta>\frac{\pi}{2}-\frac{C_1}{k}
\quad\Longrightarrow\quad
f_k(v )>\frac12, \]
and
\[ f_k(v )>0 \quad\Longrightarrow\quad
\theta>\frac{\pi}{2}-\frac{C_2}{k}.
\]
It follows from \eqref{skml>sm}, the above estimates, and \eqref{eq-smKinV} that
\[ \begin{aligned}
&\int_{\sn} f_k(v) dS (K[m], \bm L; v)  \ge   \lambda_0^{d-m}	\int_{\sn} f_k(v) dS_m(K, v)\\
& \ge \frac{ \lambda_0^{d-m}}2 \cdot \frac{\binom{l-1}{m}}{\binom{d}{m}}  
 \int_{S^{l-1}(U)}  \int_{S^{n-l-1}(U^\perp)}\int_{\frac\pi2-\frac {C_1}k}^{\frac\pi2}
      \cos^{l-m-1}\theta\,\sin^{n-l-1}\theta
 \p d\theta\p dw\p dS_m^U(K,u) \\
 & \ge \frac{ \lambda_0^{d-m}}2 \cdot  \frac{\binom{l-1}{m}(n-l)\omega_{n-l}}{\binom{d}{m}}
S_m^U(K,U\cap \sn) \cdot \int_{\frac\pi2-\frac {C_1}k}^{\frac\pi2}
      \cos^{l-m-1}\theta\,\sin^{n-l-1}\theta
 \p d\theta
 \end{aligned}\]
On the other hand, by   the spherical coordinate
\[dv =  (\cos \theta )^{k-1}(\sin \theta )^{n-k-1}dudw, \]
we have  
\[ \begin{aligned}
\int_{\sn} f_k(v) \varphi(v) dv &= \int_{S^{l-1}(U)}   \int_{S^{n-l-1}(U^\perp)}\int_0^{\pi/2} f_k(v) \varphi (v) (\cos \theta )^{l-1}(\sin \theta )^{n-l-1}d\theta \p du\p dw \\
& \le  M_0\cdot  l(n-l)\omega_l\omega_{n-l} 	\cdot  \int_{\frac\pi2-\frac {C_2}k}^{\frac\pi2}
      \cos^{l-1}\theta\,\sin^{n-l-1}\theta
 \p d\theta,
 \end{aligned}
\]
where    $M_0 =  \|\varphi\|_\infty$. By an elementary estimate in Calculus,  
\[  \frac{\int_{\frac\pi2-\frac {C_1}k}^{\frac\pi2}
      \cos^{l-m-1}\theta\,\sin^{n-l-1}\theta
 \p d\theta}{\int_{\frac\pi2-\frac {C_2}k}^{\frac\pi2}
      \cos^{l-1}\theta\,\sin^{n-l-1}\theta
 \p d\theta} \longrightarrow   \infty,  \qquad {\rm as}~k\to \infty.\]
This contradicts Proposition \ref{thm-subsolution}, which states 
\[\int_{\sn} f_k(v) dS(K[m],{\bm L};v) \le \int_{\sn} f_k(v) \varphi(v)dv.\]
Therefore, $\dim K=n$.
\end{proof}
 
 \begin{corollary}\label{cor-sm-cmX}
Under the same assumptions as in Lemma \ref{thm:c1-dimK=n}, for every Borel $\beta\subset \partial K$, we have 
\be \label{eq-c1-smcm-mix} 
S(K[m],{\bm L};\Nu_K(\beta)) = \int_{\pi_1^{-1}(\beta)\subset \nor K}  \wt S_{K[m],{\bm L}}(x,v)  \p d\hn(x,v),\quad \text{for  Borel}~ \beta \subset \partial K;   \ee
and 
\be \label{eq-c2-smcm}   \int_{{\Nu_K(\beta)}} h_K(v) \p dS(K[m],{\bm L};v)  =\int_{\Nu_K(\beta)} h_K(v)\p \varphi(v) \p dv.\ee 
\end{corollary} 
In general, $\beta \mapsto S(K[m],{\bm L}; \Nu_K(\beta))$ does not define a measure, but under the above assumptions it does.  
%\be \label{eq-c1-smcm}  S_m(K,\Nu_K(\beta)) = \Sigma_m(K,\pi_1^{-1}(\beta)) = C_m(K,\beta),  \ee

\begin{proof}
By  Lemma \ref{thm:c1-dimK=n} and  \eqref{nor-skml},  we have
\[\begin{aligned}
	S(K[m],{\bm L};\Nu_K(\beta))  
	=  \int_{\nor K} 1_{\pi_2^{-1}(\Nu_K(\beta)\cap \Omega^{d})} (x,v) \p  \wt S_{K[m],{\bm L}}(x,v)  \p d\hn(x,v).
\end{aligned} \]	
Note that $v\in \Omega^{d}$ if and only if $D{h_K}(v)$ exists. Then $(x,v) \in \pi_2^{-1}(\Nu_K(\beta)\cap \Omega^{d})$ if and only if $x= D{h_K}(v)$  and $x\in \beta$. Thus,
\be \label{eq-p2-1top1-1}\begin{aligned}
 \pi_2^{-1}(\Nu_K(\beta)\cap \Omega^{d}) &= \{(x,v)\in \nor K: v \in \Omega^{d}, ~ x= Dh_K(v) \in \beta \}  = \pi_1^{-1}(\beta)\cap \pi_2^{-1}(\Omega^{d}).
\end{aligned}
\ee 
By   Lemma \ref{thm:c1-dimK=n} and  \eqref{nor-skml} again, we see that 
\[  \int_{\nor K} 1_{\pi_2^{-1}(\sn \setminus\Omega^{d})}(x,v) \p   \wt S_{K[m],{\bm L}}(x,v)  \p d\hn(x,v) = 0.\]
Therefore  \eqref{eq-c1-smcm-mix}  holds.
 
{%\clr 
By \eqref{ineq-NuKX1}, for each closed $X\subset \partial K$
\[ \int_{\Nu_K(X)}  h_K(v) \p dS(K[m],{\bm L};v)   \le \int_{\Nu_K(X)} h_K(v)\p \varphi(v) \p dv. \]
Since $\apJ_d \pi_2 = 0$ on $\pi_2^{-1}(\sn\setminus \Omega^d) $, 
by the coarea formula and \eqref{eq-p2-1top1-1}, we have     $\hn(\sn\setminus \Omega^d) = 0$ and 
\[\begin{aligned}
	\int_{\Nu_K(X)} h_K(v)\p \varphi(v) \p dv &= \int_{\Nu_K(X) \cap \Omega^d} h_K(v)\p \varphi(v) \p dv\\
	& = \int_{\pi_2^{-1}(\Nu_K(X)\cap \Omega^d)} h_K(v) \p \varphi(v)  \apJ_d \pi_2(x,v) d\hn(x,v)\\
	& =  \int_{\pi_1^{-1}(X)} h_K(v) \p \varphi(v)  \apJ_d \pi_2(x,v) d\hn(x,v).
\end{aligned}\]
By the first assertion we just proved, for every closed $X\subset \partial K$, 
we have
\be \label{ineq-X}   \int_{\pi_1^{-1}(X)} h_K(v) \p \wt S_{K[m],{\bm L}}(x,v)  \p  d\hn(x,v) \le  \int_{\pi_1^{-1}(X)} h_K(v) \p \varphi(v)  \apJ_d \pi_2(x,v) d\hn(x,v). \ee
Since both sides  define finite Borel measures on $\partial K$,  by the inner regularity,  \eqref{ineq-X} also holds for 
for all Borel $X\subset \partial K$. Thus it   holds for both $X$ and $X^c$. However, since  $\nor K = \pi_1^{-1}(X) \sqcup \pi_1^{-1}(X^c)$, by  \eqref{nor-skml},  we have 
\[\begin{aligned} 
& \int_{\sn } h_K(v) \p d S(K[m], \bm L;v)  = \int_{\nor K}  h_K(v) \p \wt S_{K,m,\bm L} (x,v) d\hn(x,v)  \\
	=& \int_{\pi_1^{-1}(X)} h_K(v) \p  \wt S_{K,m,\bm L} (x,v) d\hn(x,v)  +   \int_{\pi_1^{-1}(X^c)} h_K(v) \p  \wt S_{K,m,\bm L}(x,v) d\hn(x,v)  \\
	\le & \int_{\pi_1^{-1}(X)} h_K(v) \p \varphi(v)  \apJ_d \pi_2(x,v) d\hn(x,v) +   \int_{\pi_1^{-1}(X^c)} h_K(v) \p \varphi(v)  \apJ_d \pi_2(x,v) d\hn(x,v) \\
	\le &  \int_{\nor K}  h_K(v) \p \varphi(v)  \apJ_d \pi_2(x,v) d\hn(x,v)  = \int_{\sn } h_K(v) \p \varphi(v) \p dv.
\end{aligned}\]
Since $h_K\in \Fm(K)$, by Theorem B, the above inequalities are all equalities. Thus 
\[ \int_{\Nu_K(X)}  h_K(v) \p dS(K[m],\bm L;v)   =  \int_{\Nu_K(X)} h_K(v)\p \varphi(v) \p dv  \]
for all Borel $X\subset \partial K$. }
\end{proof}

By using the normal bundle representation \eqref{eq-nb-repznt}, we also obtain more explicit information of our weak solution. 
	
\begin{corollary} \label{cor-abcont}
Let $\mu = \varphi \cdot \hn\llcorner_{\sn}$ with   $\varphi \in L^\infty(\sn)$,  and assume that $\mu$ has centroid at $0$ and is not concentrated on any great subsphere. Suppose $K\in \kn_{m+1}$ is a minimizer of \eqref{min-problem}, and $L_1,...,L_{d-m}$ are of class $C^{2,+}$.
Then $S(K[m], \bm L; \cdot) \ll  \hn \llcorner_{\sn}$, or equivalently  
\[S(K[m], \bm L;\omega) = \int_\omega S_{K[m],\bm L}(v) dv, \qquad {\rm for ~ Borel~} \omega \subset \sn. \]
{ where $S_{K[m],\bm L} =D_{v^\perp}(D^2h_K[m],\bm A)$ is as defined in \eqref{skml*jd2}.	}
\end{corollary}
 
\begin{proof} 
Recall that $r_1(x,v)\ge \cdots \ge  r_d(x,v)$ are the generalized principal curvature radii of $K$. By Lemma \ref{thm:c1-dimK=n}, $K\in \kn_n$, and $S_m(K,\cdot)$ is concentrated on $\Omega^d$.  By the generalized curvature radii representation, for  
\[\wt S_{K[m],{\bm L}}(x,v)=  D_{v^\perp} (P_1[m], D^2h_1P_2,\ldots,D^2h_{d-m	}P_2)(x,v),\]
there holds
\[S_m(K,\omega) = \int_{\nor^{d}K} 1_{\omega}(v)   \wt S_m(x,v) d\tH^d(x,v).\] Denote 
\[A_\infty  = \{(x,v) \in \nor K:  v\in \rint \Nu_K(x) ~{\rm and}~ r_1(x,v) = \infty \},\]
and 
\[ \eta_K  := \lf\{ (x,v)\in \nor K: v\in \rbd  \Nu_K(x)\rt\}.\]
We will show $\Sigma_m(K,A_\infty\cup \eta_K) = 0$.

\noindent{\it Step 1.} By Theorem \ref{thm-full-rep-nb},
\be \label{eq-etaK=0} \tH^d(\eta_K) = \sum_{j=0}^d\int_{\partial_j K}\int_{\Nu_K(x)} 1_{\rbd \Nu_K(x)}(v) \p \wt q_j(x,v)\p  d\tH^{d-j}(v)\p d\wt M_j(x) = 0. \ee

\noindent{\it Step 2.} For each Borel $\beta\subset \partial K$, denote 
\be\label{def-ringnuk} \mathring \Nu_K(\beta) = \{ v\in \rint \Nu_K(x) : x\in \beta\}.\ee
By the coarea formula applied to the map $\pi_2$, and by  \eqref{eq-etaK=0}, we have
\[\tH^d( \Nu_K(\beta) \setminus  \mathring\Nu_K(\beta)) =0 \quad \text{and} \quad  S(K[m], \bm L; \Nu_K(\beta) \setminus  \mathring\Nu_K(\beta)) = 0.\]

\noindent{\it Step 3.} 
Note that $r_x(x,v) = \infty$ for $v\in \rint \Nu_K(x)$ implies that $r_1(x,v') =\infty$ for all $v'\in \rint \Nu_K(x)$ such that $r_1(x,v')$ is defined.
Thus, we have
\[   \pi_2^{-1}(\mathring \Nu_K(\pi_1(A_\infty))) =   A_\infty, \]
up to an $\tH^d$-null ~set where $r_i(\cdot,\cdot)$ is not defined. 
By this, \eqref{eq-etaK=0}, Step 2, and  Corollary \ref{cor-sm-cmX}, we have
\[\begin{aligned}
&\int_{A_\infty}h_K(v) \wt S_{K[m],{\bm L}}(x,v)  \p d\hn(x,v) \\  
=&  \int_{\mathring \Nu_K(\pi_1(A_\infty))} h_K(v) \p  dS(K[m], \bm L; v) = \int_{  \Nu_K(\pi_1(A_\infty))} h_K(v) \p  dS(K[m], \bm L; v) \\
\le& \int_{\Nu_K(\pi_1(A_\infty)) } h_K(v)\varphi(v) dv  =  \int_{\mathring \Nu_K(\pi_1(A_\infty)) } h_K(v)\varphi(v) dv \\
= & 
\int_{A_\infty} h_K(v) \varphi(v)    \ap J_d\pi_2(x,v) d\tH^d(x,v) = 0,	
\end{aligned}
 \]
where  
 \[\apJ_d \pi_2(x,v)= \prod_{i=1}^{d} \frac1{\sqrt{1+r_i(x,v)^2}} = 0, \qquad {\rm for }~(x,v)\in A_\infty.\]

Since $K\in\kn_n$, we may assume $h_K>0$ on $S^d$.
Thus  we have proved that $r_1(x,v) < \infty$ for $ (\wt S_{K[m],{\bm L}} \cdot \hn\llcorner_{\sn})$-a.e. $(x,v)\in \nor K$. Note that $\apJ_d\pi_2 >0$ on $\{ r_1 < \infty \}$. Now,  by \eqref{nor-skml} and \eqref{skml*jd2}
\[S(K[m], \bm L; \omega)  = \int_{ \{ r_1 < \infty \} }  1_\omega(v) \cdot    S_{K[m],{\bm L}}(v)  \p \cdot \apJ_d \pi_2 (x,v) \p  d\tH^d(x,v), \]
for every Borel $\omega\subset \sn$. 
Applying the coarea formula, we obtain 
\[S(K[m],{\bm L}; \omega ) = \int_{\omega \subset \sn }  S_{K[m],{\bm L}}(v)  \p d\tH^d(v).\]
%Here we used the fact that \[S_m(v) = S_m(D^2h_K(v)) = \sum_{  i_1<\cdots <i_m } r_{i_1}(x,v)\cdots r_{i_m}(x,v), \] for $\tH^d$-a.e. $v\in \sn$ with $x=Dh_K(v)$. 
This completes the proof. 
\end{proof}
 
Using \eqref{eq-c2-smcm}  and  Corollary \ref{cor-abcont} one may even obtain the following fiber-wise integral identity for the weak solution: 
For each $j$ and for  $\wt M_j$-a.e. $x\in \partial_jK$, 
\[\int_{\Nu_K(x)} v \p  S_{K[m],\bm L}(v) \p  \wt h_{j}(x,v)\p d\tH^{d-j}(v) = \int_{\Nu_K(x)} v \p   \varphi(v) \p  \wt h_{j}(x,v)\p d\tH^{d-j}(v),\]
where $ \wt h_j(x,v) =  \wt q_{j}(x,v) \cdot \apJ_d\pi_2(x,v)$ and $\wt M_j$, $\wt q_j$ are provided by Theorem \ref{thm-full-rep-nb}.
However, this equation will not be used in the current paper and hence we omit its proof.

\section{Concavity of the generalized curvature operator on normal fibers }\label{sec-geom}

In this section we establish some { geometric facts of $D^2h_K$ on the normal fibers $N(K,x)$'s}. 
In particular, 
Corollary \ref{geom-concave+} reveals the geometry fact behind the Guan--Ma condition \eqref{cond-cgm}. 
In general, Lemma \ref{l-1concave}  allows us to establish classical solutions of the mixed Christoffel--Minkowski problem in Section \ref{sec-mcmp}.
 
          \begin{lemma} \label{l-1concave} Let $K\in \kn_n$. 
Suppose   there exist  $y_0,y_1\in \rint N(K,x)$ such that $D^2h_K(\cdot)$ exists at both $y_0,y_1$ and $y_t =  (1-t) y_0 + ty_1$ for some $t\in(0,1)$. Then $D^2h_K$ is $(-1)$-concave in the following sense. 

\begin{itemize}
	\item[(1)] The images of $D^2h_K(y_0), D^2h_K(y_1)$ and $D^2h_K(y_t)$ are the same, and we denote it by $E_x\subset N(K,x)^\perp$; 
	\item[(2)]  Restricted to $E_x$,
	\[\lf(D^2h_K(y_t)|_{E_x}\rt)^{-1} \ge (1-t)\lf(D^2h_K(y_0)|_{E_x}\rt)^{-1} + t \lf(D^2h_K(y_1)|_{E_x}\rt)^{-1}.\]	    
\end{itemize}            	     \end{lemma}

\begin{proof}
{\it Step 1}. Let $s\in \{0,1,t\}$.   We will show that $D^2h_K(y_s)[\xi] = 0$ for all $\xi \in \spn N(K,x)$. 
 Since $y_s \in \rint N(K,x)$, we have $y+ r\xi \in N(K,x)$ for sufficiently small $r$. Hence
\[ x= Dh_K(y) = Dh_K(y+r\xi),\]
which implies the desired result.  

\vskip 3pt

\noindent {\it Step 2.} Since  $y_0,y_1,y_t\in N(K,x)$, we have
	\[ h_K(y_t) = x\cdot y_t  = (1-t) h_K(y_0) + th_K(y_1). \]
Since $D^2h_K$ exists at $y_s$ for every  $s\in \{0,1,t\}$,
for all $\xi_0,\xi_1\in \rn$  we have
	\[ \begin{aligned}
 h_K(y_s + r \xi_s) -h_K(y_s) -r \p  x \cdot \xi_s  =      \frac{r^2}2\langle D^2h_K(y_s)[ \xi_s],  \xi_s\rangle +  o(r^2),
 \end{aligned}
\]
where $\xi_s = (1-s)\xi_0 + s \xi_1$. 
Since
\[ h_K(y_t +r \p \xi_t) \le (1-t)h_K(y_0+r\xi_0) + th_K(y_1+r\xi_1),\]
taking $r\to 0$ in the above Taylor expansions, we obtain 
\be  \label{e-6.5.1} \begin{aligned}\langle 
  D^2h_K(y_t)[\xi_t], \xi_t \rangle  \le   (1-t)\langle D^2h_K(y_0)[ \xi_0 ],  \xi_0  \rangle+ t \langle D^2h_K(y_1)[ \xi_1],  \xi_1  \rangle. \end{aligned} \ee

\vskip 3pt

\noindent {\it Step 3.}  There exists  $\varepsilon>0$ such that 
\[  y_0 - \varepsilon y_1 \, \in \,  \rint N(K,x).\]
Then  for all  $\xi  \in \rn $, 
\[ h_K(y_0 + r\xi ) \le   h_K(y_0 - \varepsilon y_1) + \varepsilon h_K \lf (y_1 + \frac r{\varepsilon}\xi \rt  ).\]
Taking the Taylor expansions, and by Step 1, we  obtain 
\[   \langle D^2h_K(y_0)[\xi], \xi \rangle \le \frac1\varepsilon \langle  D^2h_K(y_1)[\xi], \xi \rangle. \] 
Similarly, we have 
\[    \langle D^2h_K(y_1)[\xi], \xi \rangle \le \frac1\varepsilon \langle  D^2h_K(y_0)[\xi], \xi \rangle.  \]
This implies that $ \im D^2h_K(y_0) =  \im D^2h_K(y_1)$, where $\im D^2h_K(y)$ means the image of $D^2h_K(y)$. 
Consequently, the images of all $D^2h_K(y)$ are the same whenever $D^2h_K(y)$ exists and $y\in \rint N(K,x)$. We then denote it by $E_x$.

\vskip 3pt

\noindent {\it Step 4.} For the   concavity, we note the following elementary duality in linear Algebra: For each symmetric positive definite  linear map $A : E  \to E$, where $E\subset \rn $ is a linear subspace, it holds that
\[ \frac{\langle A^{-1}[z ], z\rangle }2 = \sup \lf \{ z\cdot \xi -  \frac{\langle A[\xi], \xi\rangle }2 : \p \xi \in V \rt \} \]

By  \eqref{e-6.5.1}, for all $\xi_0,\xi_1 \in E_x$, we have 
\[ \begin{aligned} 
  &   2z\cdot ( (1-t)\xi_0 + t \xi_1) - \langle  D^2h_K(y_t)[( (1-t)\xi_0 + t \xi_1)], ( (1-t)\xi_0 + t \xi_1) \rangle \\  
  \ge  & (1-t) \lf( 2 z\cdot  \xi_0 -  {\langle D^2h_K(y_0)[ \xi_0 ],  \xi_0  \rangle}\rt)
  + t \lf( 2 z\cdot  \xi_1 - {\langle D^2h_K(y_1)[ \xi_1],  \xi_1  \rangle}\rt) \end{aligned}. \]
Taking supremums over $\xi_0$ and $\xi_1$ on the right-hand side, and by the above duality, we obtain 
\[\lf \langle \lf(D^2h_K(y_t)|_{E_x}\rt)^{-1}[z],z\rt\rangle  \ge (1-t)\lf \langle \lf(D^2h_K(y_0)|_{E_x}\rt)^{-1}[z],z\rt\rangle  + t \lf \langle \lf(D^2h_K(y_1)|_{E_x}\rt)^{-1}[z],z\rt\rangle,\]
for all $z\in E_x$. 
The desired concavity assertion follows immediately. 
\end{proof}

The following lemma provides a  nice representation of $D^2h_K$ so that we can construct functions in $\Fm^+(K)$ conveniently. Here we recall that a function $f$ is said to have a representation satisfying certain properties, it means that there  is a function $\bar f$ such that $\bar f = f$ almost everywhere and $\bar f$ satisfies these properties.

     \begin{lemma}  \label{l:breplinD2} 
     There exists  an $\hn$-measurable $ X \subset \partial K$, such that 
     \[ \tH^d \lf( S^d \setminus  \bigcup_{x\in X} \rint  \Nu_K(x) \rt ) = 0,\] 
     and for each $j\in \{ 0,1,...,d\}$ and every $x\in X  \cap   \partial_j K$, 
$D^2h_K(v)$ exists for $\tH^{d-j}$-a.e. $v\in \Nu_K(x)$. 

Consequently, there exists a  representation of $D^2h_K$, such that 
\begin{itemize}
\item[(1)] for every $x\in X$,  
$D^2h_K(y)|_{E_x^\perp} = 0$, and
$y \mapsto \lf(D^2h_K(y)|_{E_x}\rt)^{-1}$ is  concave on $\rint N(K,x)$, where  $E_x$ is given by  Lemma \ref{l-1concave}; 
\item[(2)]  $D^2h_K(y) = 0$, for all
\[y \notin \bigcup_{x\in X} \rint N(K,x).\] 
\end{itemize}
      	     \end{lemma}
 \begin{proof}
Let $\Omega^*\subset \Omega^{d}$ denote the set of all twice differentiable points of $h_K$.
   By the coarea formula and Theorem \ref{thm-full-rep-nb}, 
    \[\begin{aligned}
& 0 = \hn(\sn \setminus \Omega^*) = \int_{\nor K} 1_{\sn \setminus \Omega^*}(v) \apJ_d \pi_2(x,v) \p  d\tH^d(x,v)\\
    =&	\sum_{j=0}^d\int_{\partial_jK}\int_{\Nu_K(x)}
1_{\sn \setminus \Omega^*}(v) \apJ_d \pi_2(x,v) \p \wt q_j(x,v) \,d\tH^{d-j}(v)\p d\wt M_j(x),
\end{aligned}
\] 
where $\wt q_j$ is positive.
Thus, the set 
\[\beta_j = \{x\in \partial_j K : \tH^{d-j}(\Nu_K(x)\cap (\sn \setminus \Omega^*)) >0 \}\]
is $\wt M_j$-null. Let $X = \partial K \setminus (\beta_0\cup \cdots \cup \beta_d)$. The first assertion follows. 

By Lemma \ref{l-1concave}, for each $x\in X$ and up to an $\tH^{n-j}$-null set of $N(K,x)$,  $y \mapsto  (D^2h_K(y)|_{E_x})^{-1}$   is concave on $\rint N(K,x)$. Then there is a unique matrix-valued concave function on $\rint N(K,x)$ that is equal to $y \mapsto  (D^2h_K(y)|_{E_x})^{-1}$ for $\tH^{n-j}$-a.e. $y\in \rint N(K,x)$. Setting $D^2h_K$ to be zero on the remaining $\tL^n$-null set in $\rn$, we complete the proof. Here we used the first assertion, and the fact that $D^2h_K(\cdot)$ is positively $(-1)$-homogeneous on $\rn$.  
    \end{proof}

From now on, $D^2h_K$ is always understood as the representation provided by Lemma \ref{l:breplinD2}. Then we immediately have the following corollary for $K\in \kn_n$.
 
\begin{corollary}
	\label{geom-concave+}
For  $\tH^{d}$-a.e. $v\in \sn$,  
\[ y \mapsto S_m(D^2h_K)(y)^{-1/m} \text{~is concave on~} \rint N(K,Dh_K(v)). \]
\end{corollary}  
A precise understanding of this corollary is as follows. There exists an $\hn$-null set $Z_0$, such that for all $v\in \sn\setminus Z_0$,  $Dh_K(v)$ and $D^2h_K(v)$ exist, and
$y\mapsto S_m(D^2h_K)(y)^{-1/m}$   is concave on $\rint N(K,Dh_K(v)).$ If $S_m(D^2h_K(v)) = 0$ for $v\in \rint N(K,x)$ and $x\in X$, where $X$ is provided by Lemma \ref{l:breplinD2}, then by Lemma \ref{l-1concave} we have
$S_m(D^2h_K)(y)^{-1/m} \equiv \infty$ for all $ y\in \rint  N(K,Dh_K(v))$.

\begin{rema}\label{r-dg}
	The name ``generalized curvature operator",  mentioned in the title of this section, is understood as $(D^2h_K(v)|_{E_x})^{-1}$. 
Actually, there is another way to define it from (GMT), which is essentially from differential geometry and generalized second fundamental form of submanifolds with higher-codimensions. In smooth setting, the ``generalized curvature operator" can be proved to be linear on normal fibers; Although we are able to  extend the simple but beautiful idea to  the convex geometric-measure-theoretic setting, it is very complicated  to state everything rigorous. We leave it in a future study.  
\end{rema}

 \section{Classical solution} \label{sec-mcmp}

The following lemma  will be helpful  in constructing functions in $\Fm^+(K)$. Note that, to construct a function  in $\Fm^+(K)$ for $K\in \kn_n$ with $o\in \Int K$, it suffices to define it on all the $Q_x$'s, which is   introduced in  \eqref{Qx}.

\begin{lemma} \label{biuldfm+} 
Let $K\in \kn_n$ with $o\in \Int K$.  
 Assume that $A\subset \partial K^\circ$ is   Borel  and   satisfies     that for each $x\in \partial K$, the section $Q_x \cap A$ 
is  convex  for each $x$. Let $D: \partial K \times \partial K^\circ$ be defined as
\be \label{f2}  f(x,y) :=  \dist   (  A \cap \rint Q_x , y),  \ee
with convention $\dist  (  \emptyset, y) = \operatorname{diam} K^\circ $. 
 
Then, for each $\varepsilon>0$,  there exists a closed set $X_\varepsilon\subset \partial K$  satisfying 
$\hn (\Nu_K(\partial K \setminus X_\varepsilon) < \varepsilon),$
  and such that  $f$ is continuous   on $ X_\varepsilon \times \partial K^\circ$.   
\end{lemma}

\begin{proof}
Let $\mu_K$  be the finite Borel measure on $\partial K$ defined by
\[\mu_K(\beta) = \hn(\pi_1^{-1}(\beta )), \quad {\rm for ~Borel~} \beta \subset \partial K.\] 
Here $\pi_1^{-1}(\beta) \subset \nor K$. Since $\pi_2:\nor K \to \sn$ is $1$-Lipschitz, we have
\be \label{eq<<} \hn (\Nu_K(\partial K \setminus \beta)) \le  \hn \lf (\pi_2 ( \pi_1^{-1} (\partial K \setminus \beta))\rt) \le  \mu_K(\partial K \setminus \beta).\ee 

Recall that $\{Q_x\}_{x\in \partial K}$ is an upper semi-continuous collection (see Section \ref{sec-pre1}) of compact convex sets. 
 For each fixed $y$, and for each $t>0$, 
\[\{x \in \partial K: D(x,y) <t\} = \pi_1 \lf(\{ (x,z) \in \partial K\times \partial K^\circ : z \in \rint Q_x \cap A, |z-y| < t\} \rt)\]
is the projection of a Borel set,  and hence is $\mu_K$-measurable (see e.g. Federer \cite[2.2.12]{Fed}). %Here we recall that  each Borel measure  is understood as its completion  in this paper. 
Thus $D(\cdot,y)$ is measurable for each fixed $y$.

Let $\{ z_i: i\in \mathbb N\}$ be a countable dense subset of $\partial K^\circ$. Then by Lusin's theorem, for each
map $x \mapsto D(x,z_i)$, there exists closed $X_i \subset \partial K$ satisfying
$\mu_K(\partial K\setminus X_i) < \varepsilon/2^i$, and such that $D(\cdot, z_i)$ is continuous on $X_i$. Then, for 
\[ X_\varepsilon = \bigcap_{i=1}^\infty X_i,\]
we have $\mu_K(\partial K\setminus X_\varepsilon) < \varepsilon$ and that 
$D(\cdot, z_i)$ is continuous on $X$ for all $i$. 

Note that $D(x,\cdot)$ is $1$-Lipschitz for each fixed $x$. 
It then follows that, for $(x_k,y_k) \to (x,y)$ in $\partial K\times \partial K^\circ$  there holds
\[\begin{aligned}
|D(x_k,y_k) - D(x,y)| & \le    |D(x_k,y_k) - D(x_k,z_i)| + 
|D(x_k,z_i) - D(x,z_i)| + |D(x,z_i) - D(x,y)| \\ 	
& \le |y_k-z_i|+|y-z_i| + |D(x_k,z_i) - D(x,z_i)|.
\end{aligned}
\]
For arbitrary $\delta>0$, 
select a $z_i$ such that $|y-z_i| < \delta$. Then 
\[\limsup_{k\to\infty} |D(x_k,y_k) - D(x,y)| \le 2\delta. \] 
Since $\delta$ is arbitrary,  $D$ is continuous on $X_\varepsilon\times \partial K^\circ$. By \eqref{eq<<}, $\hn(\sn \setminus \Nu_K(X_\varepsilon)) < \varepsilon.$
\end{proof}

Now  we establish the classical solution to the mixed Christoffel--Minkowski problem \eqref{mcmp-measure}, under the   assumption
\be \label{mix-convexcd} \begin{aligned}
F_m(y,M)= \frac{D(M^{-1}[m],\bm A(y))}{\varphi(y)}  \quad \text{is quasi-convex in}~(y,M) \text{~on~}  E \times \Sym_+(E^\perp) \\
\text{for each linear subspace ~} E\subset \rn \text{~with}~ 1\le \dim E\le n- m.  
 \end{aligned}
\ee
This assumption is   weaker than that of Colesanti-Focardi-Guan-Salani \cite{CFGS} for $m=1$, as will be shown in Proposition \ref{p-weaker}.

\begin{theorem}\label{B.2} Let $\mu = \varphi \cdot \hn\llcorner_{\sn}$ have a positive density $\varphi \in C(\sn),$ satisfying   
\[\int_{\sn} v \p \varphi(v) \p  dv = 0\]
and  the   quasi-convexity assumption \eqref{mix-convexcd}. Assume $L_1,...,L_{d-m}$ are of class $C^{2,+}$.  
Then there exists a unique $K\in \kn_n$  (up to translations) such that 
\[S (K[m],  {\bm L} ;\cdot )  = \mu.\]
More precisely, $S (K[m],  {\bm L} ;\cdot ) \ll \tH^d_{\llcorner S^d}$ and 
\[S_{K[m],{\bm L}} ( v) = \varphi(v).\]	
\end{theorem}

Note that  \eqref{mix-convexcd} always holds when $m=d$. 

\begin{proof}
  By Theorem 
\ref{thm-subsolution},  Lemma \ref{thm:c1-dimK=n} and Corollary \eqref{cor-sm-cmX}, the measure equation \eqref{mcmp-measure} admits a weak solution $K\in \kn_n$, satisfying $S (K[m],  {\bm L} ;\cdot ) \ll \tH^d{\llcorner_{\sn}}$.  	Without loss of generality, assume $o\in \Int K$. 

Recall that $h_K,h_i$ are viewed as positively $1$-homogeneous. Thus,  
$S_{K[m],{\bm L}}(\cdot)$ is   positively $(-d)$-homogeneous. Extend $\varphi$ to be also positively $(-d)$-homogeneous on $\rn$.  Choose the representation of $D^2h_K$ that is provided by Lemma \ref{l:breplinD2}. 
Then we consider the set 
\[A=  \lf \{  y \in  \partial K^\circ  : S_{K[m],{\bm L}}(y) \le \varphi(y) \rt \}.\]

By the quasi-convexity condition \eqref{mix-convexcd}, for each linear subspace $E\subset \rn$, 
\be \label{app-mixconv} \{ (y,M)\in  E \times  \Sym_+(E^\perp) :   D(M^{-1}[m], {\bm L}(y)) \le \varphi(y)  \} \quad {\rm is~convex}. \ee 
By Lemma \ref{l:breplinD2},  there exists  $X\subset \partial K$, such that 
\[ \hn\lf( \partial K^\circ \big \backslash  \bigcup_{x\in X} \rint Q_x \rt) = 0. \]
Moreover,  for every $x\in X$, 
\be \label{app--1ccv}(D^2 h_K(y)|_{E_x})^{-1} \quad \text{is concave for}~ y\in \rint N(K,x).\ee  
For $x\in X$,  let  $E = E_x^\perp$. Let $y_0,y_1 \in \rint Q_x \subset E$,  $M_0 = (D^2 h_K(y_0)|_{E_x})^{-1}$ and $M_1 = (D^2 h_K(y_1)|_{E_x})^{-1}$. For  $t\in (0,1)$, let $y_t =  (1-t) y_0 + t y_1 $ and $M_t =   (1-t) M_0 + t M_1$. 
Then by  \eqref{app--1ccv} and
\eqref{app-mixconv} we have  
\[  D(D^2h_K(y_t)[m], {\bm L}(y_t)) = D(D^2h_K(y_t)|_{E_x}[m], {\bm L}(y_t)) \le   D(M_t^{-1}[m],{\bm L}(y_t)) \le \varphi(y_t). \]
So $y_t \in A$. Thus, $A\cap (\rint Q_x)$ is convex for each $x\in X$.

Let $\varepsilon>0$, and let $D(x,y) = \dist (A\cap \rint Q_x, y)$ and the closed set $X_\varepsilon$ be provided by Lemma \ref{lem-aux2}. For $y\in \partial K^\circ$, take 
\[f_k(y) = \max_{x\in X_\varepsilon} \lf( D(x,y) +k x\cdot y - k\rt)_+. \]
Extend $f_k$ to be a positively $1$-homogeneous function on $\rn$. 
Then, $f_k \in \Fm^+(K)$ is continuous and nonincreasing in $k$. Moreover, as $k\to \infty$, 
\[f_k(y) \to  \cdot \max_{\substack  {x\in X_\varepsilon \\ x\cdot y =1} }  D(x,y) =: F_\varepsilon(y).\]
It is simple to see see that $F_\varepsilon(v) = 0$ when $v\notin \Nu_K(X_\varepsilon)$. 
By Theorem \ref{thm-subsolution}
\[ \int_{\sn} f_k \p S_{K[m],{\bm L}} \le \int_{\sn} f_k  \p \varphi.  \]  
Since $f_1$ is bounded on $\sn$, taking $k\to \infty$ and applying the monotone convergence theorem, we have 
\[ \int_{\Nu_K(X)}F_\varepsilon(v)\p  \cdot  (S_{K[m],{\bm L}}(v)  - \varphi(v))\p dv \le 0.  \]  
For simplicity, denote  
\[Q_{X_\varepsilon} =  \bigcup_{x\in X_\varepsilon}  Q_x.\]
If $y\in A \cap Q_x$, then $\dist(A\cap Q_x, y) =0$.  Thus $F_{\varepsilon}(y) = 0$, when $y\in   Q_{X_\varepsilon} \cap A$. By \eqref{e-cor7.0},  for $\hn$-a.e. $y\in Q_{X_\varepsilon} \setminus A$, $F_\varepsilon(y) > 0$, and  $S_{K[m],{\bm L}}(y)  - \varphi(y) >0$.
Thus,  
\[\hn \lf(\{v\in \Nu_K(X_\varepsilon) : S_{K[m],{\bm L}}(v) > \varphi(v)\}\rt) =0. \]
Since  $\hn(\sn \setminus \Nu_K(X_\varepsilon)) < \varepsilon$, and  $\varepsilon>0$ is arbitrary, we have
\[\hn \lf(\{v\in \sn : S_{K[m],{\bm L}}(v) > \varphi(v)\}\rt) =0. \]
This, together with
\[\int_{\sn} h_K \p  S_{K[m],{\bm L}}= \int_{\sn} h_K \p \varphi,\]
gives
\[S_{K[m],{\bm L}}(v) = \varphi(v)\]
for $\hn$-a.e. $v\in \sn$. The uniqueness follows from the Brunn-Minkowski inequalities for the mixed volume and is well known. 
\end{proof}

In \cite{CFGS}, Colesanti--Focardi--Guan--Salani established the solution to the mixed Christoffel problem (the case $m=1$ of mixed Christoffel--Minkowski problem), under  a path of convexity assumptions (18), in particular,  two convexity assumptions (8) and (15) in their paper \cite{CFGS} were needed.  
In the end of this paper, we show that  our requirement \eqref{mix-convexcd} is weaker than (15) in \cite{CFGS}, and we do not need  (8).    
  
We shall first collect and explain their notation in our setting. Let $m=1$, and assume $h_1,...,h_{n-2} \in  C^{4,\gamma}(\sn)$.  Let $A(y)$ be the ``mixed co-factor matrix" mentioned in \cite{CFGS}, so that 
\[S_{K,{\bm L}}(v) = \TR(AW)(v),\]
where     $W(v) = D^2h_K(v)$ for $h_K\in C^{2,\gamma}(\sn)$. Denote $A= (a_{ij})$.
  Then their assumption \cite[(15)]{CFGS} reads that
for every $1\le l\le n-2$, and every $q=1,...,d$,
\[ \lf(\delta_{ij} + \frac{\nabla_i\nabla_j (\frac{a_{qq}}\varphi)}{\frac{a_{qq}}\varphi} + \frac12\frac{\nabla_ia_{qq}\nabla_ja_{qq}}{a_{qq}^2} - \frac12\sum_{\alpha,\beta=1}^l \frac{a^{\alpha\beta}\nabla_ia_{q\alpha}\nabla_ja_{q\beta}}{a_{qq}} \rt)_{i,j=1,...,d} \ge 0.  \eqno{[{\clr 14}, (15)]}\]

\begin{proposition}\label{p-weaker}
Let  $A = (a_{ij})  \in C^{2,\gamma}(\sn)$
and	$\varphi \in C^{2,\gamma}(\sn)$ satisfy \cite[(15)]{CFGS}. Then \eqref{mix-convexcd} holds for   $m=1$.
\end{proposition}  
  
  \begin{proof} Let $E$,  $y$, $M$  be as in the condition \eqref{mix-convexcd}, and assume $y\in \sn \cap E$.  Let $\xi \in E$ and $Y\in \Sym(E^\perp)$. 
  Denote $B = A/\varphi$, $W = M^{-1}$, and 
\[B(t) = \frac{A(y+t\xi)}{\varphi(y+t\xi)}, \qquad M(t) =  M + tY,  \qquad W(t) = M(t)^{-1},  \]
for sufficiently small $t$, and  consider the function 
\[F_1(y+t\xi,  M+tY) =  \frac{D_{y^\perp}(A(y)) }{\varphi(y)} = \TR(B(t)W(t)).\] 
Let $B', M', W', B'', M'', W''$   be the first and second derivatives of $B,M,W$ at $t=0$.

Select a local orthonormal frame, such that $e_1 = \xi$. In the proof of \cite[Theorem 1.1]{CFGS}, they passed from the notation $A$ to $A/\varphi$, and hence their $A$ is actually our $B$  restricted to $y^\perp$.  Their $A''$ is the second order covariant derivative in $e_1$, and hence the relationship between them reads: $A'' = B''-B$ on $y^\perp$.
Then,  
following from their equations (42), (44), (45), (50), and (51), and by  (15), 
they proved that when $\TR(BW)=1$ and  
 \be \label{eqw1}  \TR(B'W) + \TR(BW')=0,\ee  
it holds that
\be \label{eqw2} \begin{aligned}
 \hat \Gamma_i(W,Y) &=  \TR((B''-B)W) + 2\lf (\TR (B'W') + \TR (W'W^{-1}W'B)\rt)\\
 & \ge \tilde \Gamma_i(W) \\
 &\ge \frac{a_{11}''}{a_{11}} + \frac12\lf(\frac{a_{11}'}{a_{11}}\rt)^2 - \frac12\sum_{i,j=1}^l \frac{a^{ij}a_{1,i}'a_{1,j}'}{a_11}\\
 &\ge -1. 
\end{aligned}
\ee 
where the final step follows from \cite[(15)]{CFGS}. Also, note that $a_{ij}$ and $a^{ij}$ here are with respect to $B=A/\varphi$, and in the second last inequality they made an assumption without loss of generality.   

Now we translate this in  our situation. First, \eqref{eqw1} means that
 \[ \langle DF_1(y,M), (\xi,Y)\rangle =  \TR(B'W) + \TR(BW')=0.\] 
Second, we have
\[\langle D^2F_1(y,M)[(\xi,Y)], (\xi,Y)\rangle  =  \frac {d^2}{dt^2} F(y+t\xi, M+t Y) = \TR(B''W) + 2\TR (B'W') + \TR (BW'').  \]
Finally, since $WM = I_{E^\perp}$, we have
\[ W'M + WM' = 0,\qquad W''M + 2W'M' + WM'' =0.\]
Note that $M'' =0$.  Thus 
\[W'' = -2W'M'W = 2W'W^{-1}W'.\]
Since  $\TR(BW) = 1$, we have 
\[\langle D^2F_1(y,M)[(\xi,Y)], (\xi,Y)\rangle =  \TR((B''-B)W) +  2\lf (\TR (B'W') + \TR (W'W^{-1}W'B)\rt) + 1.\]
Thus, combining the above three points, and by \eqref{eqw2}, we have 
\be \label{qsccv-ru}  \langle DF_1(y,M),(\xi,Y)\rangle = 0 \quad \Longrightarrow \quad  \langle D^2F_1(y,M)[(\xi,Y)],(\xi,Y)\rangle \ge 0.\ee 
Note that $DF_1(y,M)[(0,I_{E^\perp})] = \TR(B(y)) > 0$, which implies $DF_1(y,M) \ne 0$ for all $(y,M)$. 

Now we make approximation of $F_1$. Denote $e_0 = (0,I_{E^\perp}).$ 
For $\varepsilon \in (0,1)$,  consider 
 \[ X_{\varepsilon}(y,M ) = (y,M ) + \varepsilon \lf(|y|^2+\TR(M^2)\rt)  e_0, \quad {\rm and} \quad  F_\varepsilon(y,M) = F_1\lf(X_{\varepsilon} (y,M) \rt). \] 
Then, by a direct computation, 
\be \label{FeD1} \langle DF_\varepsilon(y,M), (\xi,Y)\rangle = \langle DF_1( X_{\varepsilon}), \p  D X_\varepsilon [(\xi,Y)]\rangle,    \ee
and  \be \label{FeD2}\begin{aligned}
	  \langle D^2F_\varepsilon(y,M) [(\xi,Y)], (\xi,Y)\rangle 
	   & =  \langle D^2F_1(X_\varepsilon) [ DX_\varepsilon[(\xi,Y)]], DX_\varepsilon[(\xi,Y)]\rangle \\ 
	& \qquad \qquad  \qquad   + \langle DF_1(X_\varepsilon), D^2X_\varepsilon[(\xi,Y), (\xi,Y)]\rangle 
\end{aligned}  \ee
where
\[ DX_\varepsilon[(\xi,Y)] = (\xi,Y) + 2\varepsilon \lf (y\cdot \xi + \TR(MY)\rt )e_0,\]
and 
\[D^2X_\varepsilon[(\xi,Y), (\xi,Y)] =   2\varepsilon \lf(|y|^2 + \TR(Y^2)\rt)e_0.  \]
Then, if $\langle DF_\varepsilon(y,M),(\xi,Y)\rangle =0 $, by \eqref{FeD1} and \eqref{qsccv-ru}, we must have
\[ \langle D^2F_1(X_\varepsilon) [ DX_\varepsilon[(\xi,Y)]], DX_\varepsilon[(\xi,Y)]\rangle  \ge 0.\]
This and \eqref{FeD2} imply that
\[	  \langle D^2F_\varepsilon(y,M) [(\xi,Y)], (\xi,Y)\rangle \ge  2\varepsilon \lf(|y|^2 + \TR(Y^2)\rt)\langle DF_1(X_\varepsilon), e\rangle >0.   \] 
Thus for every $\varepsilon\in (0,1)$ the function $F_\varepsilon$ admits the stronger condition
\be \label{qsccv-ru+}  \langle DF_\varepsilon(y,M),(\xi,Y)\rangle = 0 \quad \Longrightarrow \quad  \langle D^2F_\varepsilon(y,M)[(\xi,Y)],(\xi,Y)\rangle > 0.\ee 
If $F_\varepsilon$ is not quasi-convex, there exist $(y_0,M_0) \in E\times \Sym_+(E^\perp)$, a vector $(\xi_0,Y_0) \in E\times \Sym(E^\perp)$, and $\delta>0$,  such that 
\[F_\varepsilon(y_0,M_0) = \max_{t\in (-\delta,\delta)} F_\varepsilon(y_0+t\xi_0, M_0+t Y_0). \]
It then follows that $\langle DF_\varepsilon(y_0,M_0),(\xi_0,Y_0)\rangle = 0 $ but 
\[ \langle D^2F_\varepsilon(y_0,M_0)[(\xi_0,Y_0)],(\xi_0,Y_0)\rangle \le  0,\]  
which contradicts \eqref{qsccv-ru+}.  Thus $F_\varepsilon$ is quasi-convex for all $\varepsilon\in (0,1)$. Since $F_\varepsilon \to F_1$ point-wise as $\varepsilon \to 0$,  $F_1$ is also quasi-convex.

%We only provide a simple proof strategy here. We first construct approximate functions $F_\varepsilon$ that  satisfies a stronger form of \eqref{qsccv-ru} with ``$\ge $" replaced by $>$. Then, if $F_\varepsilon$ is not quasi-convex,  it will achieve maximum in the interior of an interval, which will contradict that stronger condition. Thus $F_\varepsilon$ must be quasi-convex for all $\varepsilon>0$, and so is $F_1$.
\end{proof}

\begin{rema} \label{rem-class}
	We have mentioned before that  the sufficient condition \eqref{mix-convexcd}  comes from the necessary condition of  concavity on normal fibers   established in Lemma \ref{l-1concave} (2). In fact, an earlier observation comes from   considering the classical Christoffel--Minkowski problem \eqref{cmp-measure}. Recall that Corollary \ref{geom-concave+}
 says that $(S_m)^{-1/m}$ is concave on almost every normal fibers $N(K,x)$. So if we assume Guan--Ma condition \eqref{cond-cgm}, then informally speaking, the function 
 \[f = \lf( \varphi^{-1/m} - S_m^{-1/m}\rt)_+ \]
 almost lies in $\Fm^+(K)$, since 
  $f|_{\rint N(K,x)}$ is already convex on each  $N(K,x)$. The only point is that it may  not be l.s.c.,  and we have to make approximations.  
\end{rema}

  \newpage

{\small 

\appendix

\section{Direct proof of   Theorem \ref{thm-full-rep-nb}}

Fix an orthonormal basis $e_1,\ldots,e_n$ of $\tr^n$,
and identify $\tr^d$ with $\SP \{e_1, \ldots,e_d\}$. 

Note that the key question behind  Theorem \ref{thm-full-rep-nb} is whether the inner measure is absolutely continuous with respect to $\tH^{d-j}$.  
In the following three lemmas (\ref{lem-bilips}, \ref{cpt-area0}, and \ref{cpt-area1}), we first consider an arbitrary $n$-dimensional convex body $L$ contained in the upper half-space:  
\be \label{Lsubuhs} L \p \subset\p   \{x\in\tr^n:\langle x,e_n\rangle>0\}.\ee
 Our approach is to use the lower graph function $f$ of $L$ and  the associated function $F$ to locally represent a part of its normal bundle by bi-Lipschitz maps defined on  the subgradient graph $G_{\partial F}$ (defined in \eqref{eq-subgraf}).  Write $(z,t)=z+te_n$ for $z\in\tr^d$ and $t\in\tr$. The lower graph function $f$ and the associated function $F$ are given by
\begin{equation}\label{eq-lower-functs}
f(z)=\min\{t\ge0:(z,t)\in L\},
\qquad
F(z)=\frac{f(z)^2+|z|^2}{2},
\quad z\in\tr^d,
\end{equation}
with   convention $\min \emptyset = +\infty$. 
Recall from Section \ref{sec-pre1} that both $f$ and $F$ are positive closed proper convex functions, with $\dom F=\dom f=P_{e_n^\perp}K$ and $F$  strictly convex.
By \eqref{as} and \eqref{Dfas},  we have $F^* \in C^{1,1}$  and  
\be\label{eq-F*-aspld}
F^*(y)=\sup_{z\in\dom f}\left\{\langle y,z\rangle-\frac{|z|^2+f(z)^2}{2}\right\}=\frac{|y|^2-d_L^{\p 2}(y)}{2}, \qquad y\in e_n^\perp.
\ee
Moreover, $F^*$ is  of class $C^{1,1}$. In fact,   
\be\label{eq-F*-nabla}
\nabla F^*(y)=P_{e_n^\perp}P_L(y),\qquad y\in e_n^\perp.
\ee
Therefore, $\nabla F^*$ is also  Lipschitz, as $P_L$ is.

\begin{lemma}\label{lem-bilips}
Let $L\in \kn_n$ satisfy \eqref{Lsubuhs}, with $f,F$ defined by
\eqref{eq-lower-functs}.
Define $\Phi:\tr^d\to\nor L$ by
\begin{equation}\label{eq-normal-chart}
\Phi(y)
=
\left(p_L(y),\frac{y-p_L(y)}{d_L(y)}\right),
\end{equation}
and define $\wt \Phi : G_{\partial F} \to \nor L$ by
\[\wt{\Phi}(z,y) = \Phi(y)
=
\left((z,f(z)),\frac{(y-z,-f(z))}{d_L(y)}\right) ,
\qquad (z,y)\in G_{\partial F}.\]
 Then  both  $\Phi$ and $\wt \Phi$ are locally bi-Lipschitz  onto $\{(x,v)\in\nor L: \langle v, e_n\rangle <0\}$.  
\end{lemma}

\begin{proof}
Note that the map $y\mapsto y-p_L(y)$ is Lipschitz, and there exists $c_0>0$ such that
$d_L(y)=|y-p_L(y)|\ge c_0$ for all $y\in\tr^d$.
It follows from the triangle inequality and the fact  $p_L$ is $1$-Lipschitz  that
\[\left|\frac{y_1-p_L(y_1)}{d_L(y_1)}-\frac{y_2-p_L(y_2)}{d_L(y_2)}\right|
\le\frac{2}{c_0}\left|(y_1-p_L(y_1))-(y_2-p_L(y_2))\right|
\le\frac{4}{c_0}|y_1-y_2|.
\]
Thus $\Phi$ is Lipschitz.

For simplicity, denote $x_n=\langle x,e_n\rangle$ for all $x\in\rn$, and denote
\[\nor_*L=\{(x,v)\in\nor L:v_n<0\}.\]

For $y\in e_n^\perp$, 
since $p_L(y) = (z,f(z))$ with $z = P_{e_n^\perp} p_L(y)$, and since $f>0$ on $e_n^\perp$, we have 
\[ v_n = \frac{y-p_L(y)}{d_L(y)} \cdot e_n = - \frac{f(z)}{d_L(y)} < 0.\]
Thus the images of both $\Phi$ and $\wt \Phi$ are in $\nor_*L$.

For each $(x,v)\in \nor_*L$,  let
 \be  \label{eq-wtphi-1}
y =x-\frac{x_n}{v_n}v, \qquad z = x - x_ne_n . \ee  
It is simple to see that $\Phi(y) = (x,v)$ and equivalently $\wt \Phi(z,y) = (x,v)$. 
Conversely, if $\Phi(y')=(x,v)$, then $y'=x+d_L(y')v$ and $0=x_n+d_L(y')v_n$, and hence $y'=x-(x_n/v_n)v$.  Since $z=\nabla F^*(y)$ for $(z,y)\in G_{\partial F}$, both $\Phi$ and $\wt\Phi$ are injective. 
Thus both $\Phi$ and $\wt \Phi$ are bijective onto $\nor_*L$, and their inverses are given by \eqref{eq-wtphi-1}. 

For $\Phi^{-1}(x,v) = x- (x_n/v_n)v$, it is the restriction to $\nor_* L$ of a smooth map on
 $\{(x,v)\in\rn\times\rn:v_n<0\}$,  and hence is locally Lipschitz on $\nor_*L$. 

Now it suffices to show that $ y\mapsto (\nabla F^*(y),y):  e_n^\perp \to G_{\partial F}$ is bi-Lipschitz. It is bijective as both $\Phi$ and $\wt \Phi$ are. 
Clearly, its inverse map is a contraction. 
For the map itself, note that $F^*$ belongs to $C^{1,1}$, which follows from \eqref{eq-F*-nabla}. 
Therefore we complete the proof. 
\end{proof}

The next lemma provides a tool to locally coordinate the 
subgradient graph $G_{\partial F}$. It is then used in Lemma \ref{cpt-area1} to calculate the local area in each tube.

We call this method to calculate the local area  by ``replacing simplicity  with complexity". In a simple case  $d=2$ and $j=1$,  Lemma \ref{cpt-area1} asks to compute the area of a trapezoid-like Borel set. Of course,  a very simple way is to compute a half of the two bases times the height;  However, instead of this, we  represent it as an integral of the length function of the sloping sides, with respect to a certain Borel measure on one base set (one of the  parallel sides).  This finally leads us to use the  Monge--Amp\'ere measures to obtain the desired representation.

\begin{lemma}\label{cpt-area0}
Let $f,F$ be the closed proper convex functions as defined by \eqref{eq-lower-functs}.
Let $V\subset\tr^d$ be a $j$-dimensional linear subspace,   and let $w_1\in V^\perp$.
Denote $V_1=V+w_1$, and define
\begin{equation}\label{eq-g-definition}
g_{w_1}(y')=F^*(y'+w_1),\qquad y'\in V.
\end{equation}
Let $g_{w_1}^*$ be the Legendre transform of $g_{w_1}$ in $V$. Then the following hold.
\begin{enumerate}
\item[(i)] We have
\begin{equation}\label{eq-g-domain}
\rint (\dom g_{w_1}^*)= P_V(\Int (\dom f)).
\end{equation}

\item[(ii)] If $\partial F(z)\cap V_1\ne\emptyset$, then
\begin{equation}\label{eq-g-value}
g_{w_1}^*(P_Vz)=F(z)-\langle w_1,z\rangle.
\end{equation}

\item[(iii)] If $\partial F(z)\cap V_1$ is a singleton, then $g_{w_1}^*$ is differentiable at $P_Vz$, with
\begin{equation}\label{eq-g-slice}
\partial F(z)\cap V_1=\{w_1+\nabla g_{w_1}^*(P_Vz)\}.
\end{equation}
\end{enumerate}
\end{lemma}

\begin{proof}
 
On  one hand,   since  for every $z\in\dom f$, 
\[ F^*(y'+w_1) + F(z) \ge \langle y'+ w_1,z\rangle, \]
we have
\be\label{eq-g-bound}
 g_{w_1}^*(P_Vz)=\sup_{y'\in V}\{\langle y',P_Vz\rangle-F^*(y'+w_1)\} 
\le F(z)-\langle w_1,z\rangle<+\infty.
\ee
Thus $P_V(\dom f)\subset\dom g_{w_1}^*$.

On the other hand, for $z'\in\rint(\dom g_{w_1}^*)$, there exists $y'\in\partial g_{w_1}^*(z')$.
Recall that $F^*$ is $C^{1,1}$. By the duality \eqref{eq-Fenkl-dual} and a direct computation, 
\[
z'=\nabla g_{w_1}(y')=P_V\nabla F^*(y'+w_1)\in P_V(\dom f).
\]
Since $P_V(\dom f) = P_V L$ is compact,
\[
\dom g_{w_1}^*\subset\overline{\rint(\dom g_{w_1}^*)}\subset P_V(\dom f).
\]		
This proves (i).

Suppose that $y'+w_1\in\partial F(z)$ for some $y'\in V$.
By   \eqref{eq-Fenkl-dual},
\[ F(z) + F^*(y'+w_1) =  \langle y' + w_1, z\rangle.\]
It follows that
\[
F(z)-\langle w_1,z\rangle
=\langle y',P_Vz\rangle-g_{w_1}(y')\le g_{w_1}^*(P_Vz).
\]
This, together with the reverse inequality \eqref{eq-g-bound}, proves (ii).

Now suppose $\partial F(z)\cap V_1$ is a singleton.
For  every $y''\in V$, by \eqref{eq-g-value} and the duality \eqref{eq-Fenkl-dual}, we obtain 
\[
\begin{aligned}
y''\in\partial g_{w_1}^*(P_Vz)
&\iff F^*(y''+w_1)+F(z)=\langle y''+w_1,z\rangle\\
&\iff y''+w_1\in\partial F(z).
\end{aligned}
\]
Hence
\begin{equation}\label{eq-g-subgradient}
\partial g_{w_1}^*(P_Vz)=P_V\left(\partial F(z)\cap V_1\right).
\end{equation}
Since the right-hand side is a singleton, we see that $g_{w_1}^*$ is differentiable at $P_Vz$ and hence (iii) follows.
\end{proof}

We also note that if $\dim\partial F(z)=d-j$ and there exist affinely independent $a_0,\ldots,a_{d-j}\in V^\perp$   with $\partial F(z)\cap(V+a_i)\ne\emptyset$ for every $i$, then
$P_{V^\perp}:\aff \partial F(z)\longrightarrow V^\perp$  is an affine isomorphism.
In this case, for every  $w\in V^\perp$,  $\partial F(z)\cap(V+w)$ is either empty or a singleton.

Let $L,f,F$ be as in Lemma \ref{cpt-area0}. Recall that $e_n^\perp$ is identified with $\tr^d$ in this setting. Denote
\[ \Q_*^{n-j}=\{(p_0,p_1,\ldots,p_{d-j})\in\Q^{n-j}:p_0\ne0\}, \]
and denote
\be\label{def-dj} D_j=\{z\in\tr^d:\dim\partial F(z)=d-j\}.\ee
Let $\pp=(p_0,\ldots,p_{d-j})\in\Q_*^{n-j}$.
Suppose $V=\SP\{e_{d-j+1},\ldots,e_d\}$, and denote $V^\perp=\SP\{e_1,\ldots,e_{d-j}\}$, where the orthogonal complement is taken in $\tr^d$. Set
\[
a_0=\sum_{i=1}^{d-j}p_i e_i,\qquad a_i=a_0+p_0e_i,\quad i=1,\ldots,d-j.
\]
Denote the standard simplex by
\[
\Delta_{d-j}=\left\{\pt=(t_1,\ldots,t_{d-j})\in[0,1]^{d-j}:\sum_{i=1}^{d-j}t_i\le1\right\},\qquad t_0=1-\sum_{i=1}^{d-j}t_i,
\]
and denote the simplex corresponding to $\pp$ by
\[ \Delta_{d-j}(\pp)=\conv\{a_0,\ldots,a_{d-j}\}. \]
Let $T_\pp$ be a tube, whose cross-sections are all simplices, given by
\[ T_\pp=\Delta_{d-j}(\pp)+V. \]
When $j=d$, $a_0=0$, $\Delta_0=\{0\}$ and $T_\pp=V=\tr^d$, independently of $p_0$.

Define 
\be\label{eqdj}
D_{j,\pp}=\left\{z\in D_j:\partial F(z)\cap(V+a_i)\text{ is a singleton},\quad i=0,\ldots,d-j\right\}.
\ee 
Then $\partial F(z) \cap (V+a_i)$ is a singleton for $i=0,...,d-j$. 
Applying Lemma \ref{cpt-area0} for $V_1=V+a_i$ respectively, we obtain convex potentials $g_0^*,\ldots,g_{d-j}^*$, which are finite on
\[ \Omega=\Int_V P_V(\dom f), \]
and are differentiable on $P_V(D_{j,\pp})\subset\Omega$, and
\be \label{cpotentials} 
\partial F(z)\cap(V+a_i)=\{\nabla g_i^*(P_Vz)+a_i\},  \qquad  z\in D_{j,\pp},\quad i=0,\ldots,d-j. \ee

Let $G_{\bf t}:\Omega\to\tr$ be defined by
\be\label{eqdef-fti} G_{\bf t}(z')=\sum_{i=0}^{d-j}t_i g_i^*(z'),\qquad \pt\in\Delta_{d-j}.\ee
By the definition of mixed Monge--Amp\`ere measure in \eqref{def-MA}, for Borel $\beta\subset\Omega$,
\be\label{mixedma-ap1}
\tH^j(\partial G_{\bf t}(\beta))=\MAM(G_{\bf t})(\beta)
=\sum_{|\alpha|=j}t_0^{\alpha_0}\cdots t_{d-j}^{\alpha_{d-j}}m_\alpha(\beta)
\ee
is a polynomial whose coefficients are locally finite Borel measures given by
\[
m_\alpha(\beta)=\frac{j!}{\alpha_0!\cdots\alpha_{d-j}!}
\MAM\left(g_0^*[\alpha_0],\ldots,g_{d-j}^*[\alpha_{d-j}]\right)(\beta).
\] 
 
\begin{lemma}\label{cpt-area1}
Let $L,f,F,V,T_\pp$ and $D_{j,\pp}$, with $\pp\in \Q_*^{n-j}$, be as introduced above. Then there exist a $\sigma$-finite Borel measure $M_{j,\pp}$ on $D_{j,\pp}$ and a  Borel function $r_{j,\pp}$ on $G_{\partial F} $ such that
\be\label{eq-cptarea2}
\tH^d\left(A\cap\partial F(D_{j,\pp})\cap T_\pp\right)
=\int_{D_{j,\pp}}\int_{\partial F(z)\cap T_\pp}1_A(y)r_{j,\pp}(z,y)\,d\tH^{d-j}(y)\p dM_{j,\pp}(z)
\ee
for every Borel $A\subset\tr^d$.
Moreover, $r_{j,\pp}(z,y)>0$ for $M_{j,\pp}$-a.e. $z$ and $\tH^{d-j}$-a.e. $y\in\partial F(z)\cap   T_\pp$.
\end{lemma}

\begin{proof}
Let  $g_i^*$ and $G_{\pt}$ for $\pt \in \Delta_{d-j}$ be given as above.   
By Lemma \ref{cpt-area0}, $G_{\bf t}$ is differentiable at each $z'\in P_V(D_{j,\pp})$. Denote 
\be\label{eqdef-fti+}
\psi(z',\pt) =\sum_{i=0}^{d-j}t_i\left(\nabla g_i^*(z')+a_i\right) =\nabla G_{\bf t}(z')+a_0+p_0\sum_{i=1}^{d-j}t_i e_i.
\ee
By the definition of $z\in D_{j,\pp}$, and since $\dim\partial F(z)=d-j$, 
$P_{V^\perp}:\aff \partial F(z)\longrightarrow V^\perp$  is an affine isomorphism. Thus
\[ \partial F(z)\cap T_\pp=\{\psi(P_Vz,\pt):\pt\in\Delta_{d-j}\}. \]
Also, for each fixed $\pt$, $\psi_{\bf t}=\psi(\cdot,\pt)$ is injective on $P_V(D_{j,\pp})$. In fact, if $y = \psi_\pt(P_Vz_1) = \psi_\pt(P_Vz_2)$, then $y\in \partial F(z_1) \cap \partial F(z_2)$ and hence 
 $z_1= z_2 = \nabla F^*(y)$. 
Moreover, for    
\[ w = \sum_{i=0}^{d-j} t_ia_i = a_0+p_0\sum_{i=1}^{d-j}t_i e_i \in \Delta_{d-j}(\pp), \qquad \pt\in \Delta_{d-j},\]we have
\[A\cap\partial F(D_{j,\pp})\cap (V+w) =  A\cap\psi_{\bf t}(P_V(D_{j,\pp})). \]
Therefore, by Fubini's theorem, 
\be\label{area-fubini}
\begin{aligned}
\tH^d(A\cap\partial F(D_{j,\pp})\cap T_\pp)&=   \int_{\Delta_{d-j}(\pp)}\tH^j\left(A\cap\partial F(D_{j,\pp})\cap (V+w)\right)\,dw .	\\
&=|p_0|^{d-j}
\int_{\Delta_{d-j}}\tH^j\left(A\cap\psi_{\bf t}(P_V(D_{j,\pp}))\right)\,d\pt.	
\end{aligned}
\ee
Since $\psi_{\bf t}$ is injective, by \eqref{mixedma-ap1},
\[
\tH^j\left(A\cap\psi_{\bf t}(P_V(D_{j,\pp}))\right)
=\sum_{|\alpha|=j}t_0^{\alpha_0}\cdots t_{d-j}^{\alpha_{d-j}}
m_\alpha\left(P_V(D_{j,\pp})\cap\psi_{\bf t}^{-1}(A)\right).
\]
Substituting this into \eqref{area-fubini} and by Fubini's theorem again, we obtain
\be\label{eq-cptarea1}
\tH^d(A\cap\partial F(D_{j,\pp})\cap T_\pp)
=|p_0|^{d-j}\cdot \sum_{|\alpha|=j}
\int_{P_V(D_{j,\pp})}\int_{\Delta_{d-j}}
t_0^{\alpha_0}\cdots t_{d-j}^{\alpha_{d-j}} \cdot1_A(\psi(z',\pt))\,d\pt\p dm_\alpha(z').
\ee

Let $\xi:P_V(D_{j,\pp})\to D_{j,\pp}$ be the inverse of $P_V$ restricted to $D_{j,\pp}$.
 Lemma \ref{cpt-area0} implies that $\xi $ is well-defined. Now let
\[ M_{j,\pp}=\sum_{|\alpha|=j}\xi_\#\left(m_\alpha\llcorner P_V(D_{j,\pp})\right). \]
The measures $m_\alpha$ are $\sigma$-finite on $\Omega$,   so is $M_{j,\pp}$. 
Denote the Radon--Nikodym derivatives by
\be\label{meas-diffs}
r_{j,\pp,\alpha}(z)=\frac{d\xi_\#(m_\alpha\llcorner P_V(D_{j,\pp}))}{dM_{j,\pp}}(z),\qquad z\in D_{j,\pp}.
\ee
Then, for $M_{j,\pp}$-almost every $z$,
\be \label{rjpa-post}  \sum_{|\alpha|=j}r_{j,\pp,\alpha}(z)=1,\qquad r_{j,\pp,\alpha}(z)\ge0. \ee

Recall from \eqref{eqdef-fti+} that for each fixed $z\in D_{j,\pp}$, $\pt\mapsto\psi(P_Vz,\pt)$ is an  affine isomorphism.
Let $\varepsilon_1,\ldots,\varepsilon_{d-j}$ denote the standard basis of $\tr^{d-j}$, and set $\varepsilon_0=0$. Making the change of variable
\be\label{eq-afftrs}
y=\psi(P_Vz,\pt)=\sum_{i=0}^{d-j}t_i\psi(P_Vz,\varepsilon_i),
\ee
we have
\[
d\tH^{d-j}(y)=s_j(z)\p d\pt.
\]
Here  $s_j(z)>0$ is the Jacobian of this  affine isomorphism, and we set  $s_d=1$. 
Now, for  $y = \psi(P_Vz,\pt)\in\partial F(z)\cap T_\pp$, define 
\[
q_\alpha(z,y)=t_0^{\alpha_0}\cdots t_{d-j}^{\alpha_{d-j}}.
\]
Finally,  let 
\[
r_{j,\pp}(z,y)=\frac{|p_0|^{d-j}}{s_j(z)}
\sum_{|\alpha|=j}q_\alpha(z,y)r_{j,\pp,\alpha}(z),
\]
and substitute it into  \eqref{eq-cptarea1}, we obtain the desired representation  \eqref{eq-cptarea2}. 
By  $s_j>0$ and \eqref{rjpa-post}, and noticing that for each $\alpha$ and every $z\in D_{j,\pp}$  $q_\alpha(z,y)$ is positive $\tH^{d-j}$-a.e. $y\in\partial F(z)\cap   T_\pp$,  
we deduce the  positivity of $r_{j,\pp}$.
\end{proof}

With the aid of the previous two lemmas, we are able to compute the area of  the subgradient graph $G_{\partial F}$  locally in one tube. Now, we aim to establish a global area formula, and  we  begin with more preparations.  

Denote by $O_{d,j}$ the set of ordered $(d-j)$-tuples of integers:
\[ O_{d,j}=\{\sigma=(\sigma^1,\ldots,\sigma^{d-j}):1\le\sigma^1<\cdots<\sigma^{d-j}\le d\}. \]
For $\sigma\in O_{d,j}$, let
\[ V(\sigma)=\SP\{e_i:i\in\{1,\ldots,d\}\setminus\{\sigma^1,\ldots,\sigma^{d-j}\}\}, \]
and for $\pp\in\Q_*^{n-j}$, set
\[
a_0(\sigma,\pp)=\sum_{i=1}^{d-j}p_i e_{\sigma^i},\qquad
 a_i(\sigma,\pp)=a_0(\sigma,\pp)+p_0e_{\sigma^i},\quad i=1,\ldots,d-j.
\]
Denote the corresponding simplex and tube by
\[
\begin{aligned}
\Delta_{d-j}(\sigma,\pp)&=\conv\{a_0(\sigma,\pp),\ldots,a_{d-j}(\sigma,\pp)\},\\
T(\sigma,\pp)&=\Delta_{d-j}(\sigma,\pp)+V(\sigma),\\
V_i(\sigma,\pp)&=V(\sigma)+a_i(\sigma,\pp),\qquad i=0,\ldots,d-j.
\end{aligned}
\]
Define
\[
D_{j,\sigma,\pp}=\left\{z\in D_j:\partial F(z)\cap V_i(\sigma,\pp)\text{ is a singleton},\quad i=0,\ldots,d-j\right\}.
\]
Then $\partial F(z) \cap (V_i(\sigma,\pp))$ is a singleton for $i=0,...,d-j$. 
When $\sigma=(1,\ldots,d-j)$, these definitions agree with $V,T_\pp,D_{j,\pp}$ above.
 For $j=d$, it is understood as   $V(\sigma)=\tr^d$ for the unique $\sigma\in O_{d,d}$.
  For each fixed $j$, the countable class of all such tubes is denoted by
\[ \MT=\left\{T(\sigma,\pp):\sigma\in O_{d,j},\ \pp\in\Q_*^{n-j}\right\}. \]

\begin{lemma}\label{lem-eq-8.4}
Let $L,f,F,D_j$ be as   above.
Assume $E\subset\tr^d$ is a compact convex set with nonempty interior.
Then there exist finite Borel measures $M_j$ (depending on $E$) on $D_j$ and  Borel functions $q_j$ on $G_{\partial F}$, such that  for every Borel $A\subset\tr^d$,
\be\label{aim-area-rd}
\tH^d(A\cap E)=\sum_{j=0}^d\int_{D_j}\int_{\partial F(z)\cap E} 1_A(y) \p q_j(z,y)\,d\tH^{d-j}(y)\p dM_j(z). \ee
Moreover, $q_j(z,y)>0$ for $M_j$-a.e. $z\in D_j$ and $\tH^{d-j}$-a.e. $y\in\partial F(z)\cap E$.  
\end{lemma}

\begin{proof} 
Lemma \ref{cpt-area1} gives a local formula in each tube $T_\pp$ when $\sigma=(1,\ldots,d-j)$.
Clearly, such type formulas also hold for all $T(\sigma,\pp)\in\MT$. Denote the related measure and density by $M_{j,\sigma,\pp}$ and $r_{j,\sigma,\pp}$.

Fix $j$, and let $z\in D_j$. Since $\dim\partial F(z)=d-j$ for $z\in D_j$, for every $y\in\rint\partial F(z)$ there exist $\sigma\in O_{d,j}$ and $\pp\in\Q_*^{n-j}$, such that $y\in\Int T(\sigma,\pp)$ and   that $\partial F(z)\cap V_i(\sigma,\pp)$ is a singleton for  $i=0,...,d-j$.  
Then $z\in D_{j,\sigma,\pp}$. 

Since $\MT$ is countable, we may relabel these tubes as
\[ \MT=\{T(\sigma_i,\pp_i):i=1,2,\ldots\}. \]
For $j=d$, all the tubes are just $\tr^d$. Denote
\be \label{sets-pi} P_i=\partial F(D_{j,\sigma_i,\pp_i})\cap T(\sigma_i,\pp_i). \ee 
Then the above argument says that 
$\bigcup_i P_i$ covers $\bigcup_{z\in D_j}\rint\partial F(z)$. The remaining proof is divided into  three steps. 

\vskip 3pt   

\noindent{\it Step 1.} We  show that the relative boundaries of $\partial F(z)$ form a null set: 
\be\label{eq-fibbd=0} 
\tH^d\left(\bigcup_{z\in D_j}  \rbd \p \left (\partial  F(z) \right)   \right)=0. 
\ee 
Assume $j < d$, since the case $j = d$ is clear. Since every $z \in D_j$ belongs to some $D_{j,\sigma_i,\pp_i}$,  it suffices to fix a $ ( \sigma, \pp ) $ and consider 
\[ N=\bigcup_{z\in D_{j,\sigma,\pp}} \rbd \p \left (\partial F(z) \right) =  \bigcup_{z \in D_{j,\sigma,\pp}} \beta(z), \] 
where $\beta(z) = \rbd (\partial F(z))$. 
For simplicity, write $ V = V(\sigma) $ 
and $a_i=a_i(\sigma,\pp)$.   Let $g_i^*$ be as in the proof of Lemma \ref{cpt-area1}, and 
\[ \bar a = \frac1{n-j} \sum_{i=0}^{d-j} a_i, \qquad 
\bar G(P_Vz) = \frac1{n-j} \sum_{i=0}^{d-j} g_i^*(P_Vz),  \qquad \bar y(z) = \nabla \bar G( P_V z ) + \bar a. \]
The point $\bar y(z)$ is the centroid of the simplex $ T_{j,\sigma,\pp} \cap \partial F(z)$, and hence belongs to $ \rint \p \partial F(z)$. 
For $ 0 < s < 1 $, let 
\[ \beta_s (z) = \{  sy + (1-s) \bar y(z): y \in \beta (z)  \}, \qquad z\in D_{j,\sigma,\pp},\]
and 
\[ N_s=  \bigcup_{z\in D_{j,\sigma,\pp}} \beta_s(z). \]
Then $\beta_s(z) \subset \rint \partial F(z)$, and $\tH^{d-j}(\beta_s(z)) = 0$.  
 Applying Lemma \ref{cpt-area1} to the countably many tubes that cover   $\rint \p \partial F(z)$ for all $z\in D_{j,\sigma,\pp}$,  we obtain   $\tH^{d}(N_s) = 0$. 

Now we still work in the fixed tube $T_{\sigma,\pp}$. Denote $W= V^\perp$. 
For every $w\in W$, let $g_w(y')=F^*(y'+w)$ for $y'\in V$. By the definition of $D_{j,\sigma,\pp}$, we see that 
\be \label{rizn-aff} P_W : \aff  \partial F(z) \to W \qquad  \text{is an affine isomorphism}.\ee 
Thus, 
 $\partial F(z)\cap(V+w) \ne \emptyset$ if and only if it is a singleton. Then Lemma \ref{cpt-area0} implies
\be \label{eq-co-aff}  \partial F(z)\cap(V+w)=\{w+\nabla g_w^*(P_Vz)\}
\quad\text{whenever} ~ \partial F(z)\cap(V+w) \ne \emptyset. \ee
Denote
\[ D_w= \{   z\in D_{j,\sigma,\pp} : \p   \partial F(z)\cap(V+w)\cap N\ne\emptyset\},\quad {\rm and}~
w_s=sw+(1-s)\bar a. \]
For $z\in D_w$, by convexity of $\partial F(z)$ and \eqref{eq-co-aff}, we have
\[
\nabla g_{\bar a}^*(P_Vz)=\nabla\bar G(P_Vz),\qquad
\nabla g_{w_s}^*(P_Vz)
=s\nabla g_w^*(P_Vz)+(1-s)\nabla\bar G(P_Vz).
\]
Consequently, 
\[  
N\cap(V+w) =w+\nabla g_w^*(P_VD_w),\quad 
N_s\cap(V+w_s) =w_s+\nabla\left(sg_w^*+(1-s)\bar G\right)(P_VD_{w}).\]
Note that $g_w^*$ and $\bar G$ are proper closed convex functions  that are finite on $\rint P_V(\dom f)$ and differentiable on $D_w$. 
By Fubini's theorem and   \eqref{def-MA}, we have
\[
\begin{aligned}
0=\tH^d(N_s)&= \int_{W} \tH^j(N_s\cap(V+w_s))\,d\tH^{d-j}(w_s)\\
&=s^{d-j}\int_{W} \MAM\left(sg_w^*+(1-s)\bar G\right)(P_V D_w)\,d\tH^{d-j}(w)\\
&\ge s^d\int_{W} \MAM(g_w^*)(P_V D_w)\,d\tH^{d-j}(w)=s^d\tH^d(N).
\end{aligned} \]
Here $s^{d-j}$ is the Jacobian of the map $w\mapsto w_s$.
Thus $\tH^d(N)=0$, and then we have \eqref{eq-fibbd=0}.
Therefore,  the sets $P_i$, $i\ge 1$, for all $j$, 
given by \eqref{sets-pi},   cover $\tr^d$ up to a $\tH^d$-null set.

\vskip 3pt  

\noindent{\it Step 2.} Now we prove the formula  \eqref{aim-area-rd}. 
Fix $j$. Extend $M_{j,\sigma_i,\pp_i}$ to $D_j$ by letting
\[
M_{j,\sigma_i,\pp_i}(\omega)
=M_{j,\sigma_i,\pp_i}(\omega\cap D_{j,\sigma_i,\pp_i}),
\qquad \text{for every Borel }\omega\subset D_j.
\]
Make the sets $P_i\cap E$ pairwise disjoint by setting
\[
Q_1=P_1\cap E,\qquad
Q_i=(P_i\cap E)\setminus\bigcup_{k=1}^{i-1}(P_k\cap E),\quad i\ge2.
\]
For $z\in D_{j,\sigma_i,\pp_i}$, define
\[
R_i(z)=\int_{\partial F(z)\cap T(\sigma_i,\pp_i)}
1_{Q_i}(y)r_{j,\sigma_i,\pp_i}(y)\,d\tH^{d-j}(y),
\]
and set $R_i=0$ outside $D_{j,\sigma_i,\pp_i}$. Here, we used an abbreviation that $r_{j,\sigma_i,\pp_i}(y) = r_{j,\sigma_i,\pp_i}(z,y)$, since $z = \nabla F^*(y)$. 
From \eqref{eq-afftrs}, we infer that $R_i$ is Borel.
Let 
\[
dM_{j,i}=R_i\,dM_{j,\sigma_i,\pp_i},\qquad {\rm and} \qquad 
M_j=\sum_{i=1}^\infty M_{j,i}.
\]
By \eqref{eq-cptarea2},
\[
M_{j,i}(\omega)=\tH^d(Q_i\cap\partial F(\omega)),
\qquad \text{for every Borel }\omega\subset D_j.
\]
Consequently,
\be\label{eqdef-Mj}
M_j(D_j)=\sum_i\tH^d(Q_i)\le\tH^d(E)<\infty.
\ee

Since $M_{j,i}$ is absolutely continuous w.r.t. $M_j$, there are Borel functions $h_i:D_j\to[0,1]$ such that 
\[
h_i(z)=\frac{dM_{j,i}}{dM_j}(z)\qquad M_j\text{-a.e. }z.
\]
Since $\int R_i\,dM_{j,\sigma_i,\pp_i}<\infty$, we have
$0<R_i<\infty$ for $M_{j,i}$-a.e. $z\in D_j$. For $(z,y)\in G_{\partial F}$ with $z\in D_j$, define
\be\label{eq-rj-definition}
q_j(z,y)=\sum_{i=1}^\infty 1_{Q_i}(y)r_{j,\sigma_i,\pp_i}(y)
\frac{h_i(z)}{R_i(z)},
\ee
and set $q_j(z,y) = 0$ when   $R_i(z)\notin(0,\infty)$.
Also,  set $q_j(z,y)=0$ when $z\notin D_j$. 
Now \eqref{eq-cptarea2} implies
\[
\tH^d(A\cap Q_i)
=\int_{D_j}\int_{\partial F(z)\cap Q_i}
1_A(y)r_{j,\sigma_i,\pp_i}(y)\frac{h_i(z)}{R_i(z)}
\,d\tH^{d-j}(y)\p dM_j(z).
\]
Summing over $i$ and $j$, and using \eqref{eq-fibbd=0},
we establish \eqref{aim-area-rd}.

Meanwhile,
\be\label{eq-Mj-push}
M_j(\omega)=\sum_{i=1}^\infty\tH^d(Q_i\cap\partial F(\omega))
=\tH^d(E\cap\partial F(\omega)),
\qquad \text{for every Borel }\omega\subset D_j.
\ee

\noindent{\it Step 3.} 
Now we fix $j$ and prove the positivity of $q_j$. There are Borel functions on $D_j$ such that
\[
V_j^{(i)}=\frac{dM_j}{d(M_j+M_{j,\sigma_i,\pp_i})},
\qquad
V_{j,i}=\frac{dM_{j,\sigma_i,\pp_i}}
{d(M_j+M_{j,\sigma_i,\pp_i})}.
\] 
Then $0< V_j^{(i)}\le 1$ for $M_j$-a.e. $z\in D_j$. By this and Lemma \ref{cpt-area1}, for each $i$ there exists Borel set $A_{0,i} \subset D_{j,\sigma_i,\pp_i}$ with $M_j(A_{0,i})=0$ such that, for  every  $z\in D_{j,\sigma_i,\pp_i} \setminus A_{0,i}$,  we have $0<V_j^{(i)}(z)\le1$ and   
\[V_{j,i}(z)>0 \qquad \Longrightarrow \qquad r_{j,\sigma_i,\pp_i}(z,y) > 0 ~\text{for}~ \tH^{d-j}\text{-a.e.} \, y\in \partial F(z)\cap P_i\cap E.\]
Comparing \eqref{aim-area-rd} with \eqref{eq-cptarea2}
on $P_i\cap E$, and recalling that $z=\nabla F^*(y)$,
for every  $z\in D_{j,\sigma_i,\pp_i} \setminus A_{0,i}$, we have 
$0<V_j^{(i)}(z)\le1$ and
\be\label{eq-rj-local-cmpir}
q_j(z,y)=r_{j,\sigma_i,\pp_i}(y)
\frac{V_{j,i}(z)}{V_j^{(i)}(z)}
\ee
for $\tH^{d-j}$-a.e. $y\in\partial F(z)\cap P_i\cap E$.
Denote
\[
A_0=\bigcup_{i=1}^\infty \left(A_{0,i} \p
  \cup \p  \{z\in D_{j,\sigma_i,\pp_i}: \rint \partial F(z) \cap \Int E = \emptyset \}\right).
\]
Then $M_j(A_0)=0$.

For each $z\in D_j\setminus A_0$, denote
\[
U(z)=\rint\partial F(z)\cap\Int E, \qquad  I(z)=\{i:z\in D_{j,\sigma_i,\pp_i}, ~U(z)~\cap \Int T_{\sigma_i,\pp_i} \ne \emptyset\}.
\]
Suppose to the contrary that there is a Borel set
$\omega\subset D_j\setminus A_0$ with $M_j(\omega)>0$ such that
\[
\tH^{d-j}\{y\in\partial F(z)\cap E:q_j(z,y)=0\}>0,
\qquad z\in\omega.
\]

%We will frequently use \eqref{eq-rj-local-cmpir}. 
If $z\in \omega$, then there exists $i\in I(z)$ such that
$V_{j,i}(z) = 0$. Then $q_j = 0$ a.e. on  $\partial F(z) \cap P_i\cap E$. Since $\tH^{d-j}(\partial F(z) \cap P_i\cap E)>0$, if another piece $P_k\cap E$ meets  
$\partial F(z) \cap P_i\cap E$ in a set with  positive $\tH^{d-j}$-measure, then we must have 
$V_{j,k}(z) = 0$. However, all the sets $ U(z) \cap  \Int T_{\sigma_i,\pp_i} $, $i\in I(z)$, form a relatively open cover of $U(z)$.  
As a result, on the whole convex set $U(z) = \rint \partial F(z) \cap \Int E$, we   have $q_j = 0$ a.e.
 
Since $M_j=\sum_k M_{j,k}$, there exists $k$ with $M_{j,k}(\omega)>0$. However, by the definition of $M_{j,k}$ and \eqref{aim-area-rd},
\[
0<M_{j,k}(\omega)
=\tH^d(Q_k\cap\partial F(\omega))
=\int_\omega\int_{\partial F(z)\cap Q_k}
q_j(z,y)\,d\tH^{d-j}(y)\p dM_j(z)=0,
\]
a contradiction! Thus $q_j>0$ for $M_j$-a.e. $z\in D_j$ and $\tH^{d-j}$-a.e. $y \in \partial F(z)\cap E$.
\end{proof}

We now return to a general convex body $K$ and establish the following

\begin{proof}[Proof of Theorem \ref{thm-full-rep-nb}] 
\emph{Step 1.} 
We first  consider a general convex body $L \subset \{x: x\cdot e_n>0\}$,  
with $f,F,\Phi,D_j,M_j,q_j$  and the compact convex set $E$ be as in Lemmas \ref{lem-bilips}, \ref{cpt-area0}, \ref{cpt-area1}, and \ref{lem-eq-8.4}. 
Write 
\[
\Phi(y)=\left(p_L(y),\frac{y-p_L(y)}{d_L(y)}\right)=(p_L(y),v_L(y)), \quad {\rm and} \quad \xi(z)=(z,f(z)).
\]
Then, $\xi(D_j)\subset\partial_jL$ for $j=0,1,...,d$, and $\Phi: E \to \Phi(E) \subset \{(x,v)\in \nor L: v_n<0\}$ is bi-Lipschitz.  Then $\J_d \p \Phi(y)>0$ for $\tH^d$-a.e. $y\in E$, and 
$\J_{d-j} v_L(y) >0$ for $\tH^{d-j}$-a.e. $y\in \partial F(z)$. Here $\J_{d-j} v_L$ is taken on  $\aff (\partial F(z))$.    
Define
\be\label{eq-rhoj-nb}
\rho_j(\Phi(y))=q_j(z,y) \cdot \frac{\J_d \p \Phi(y)}{\J_{d-j}v_L(y)}.
\ee
Denote $\mu_j=\xi_\#M_j$. Since $M_j$ is finite, so is $\mu_j$.
For every Borel $\beta\subset\Phi(E)$, applying the area formula, \eqref{aim-area-rd} and the change of variable, and then the area formula on each   $\partial F(z)$, we obtain
\[
\begin{aligned}
\tH^d(\beta)&=\int_E1_\beta(\Phi(y))\J_d\Phi(y)\,d\tH^d(y)\\
&=\sum_{j=0}^d\int_{D_j}\int_{\partial F(z)\cap E}
1_\beta(\Phi(y))q_j(z,y)\J_d\Phi(y)\,d\tH^{d-j}(y)\p dM_j(z)\\
&=\sum_{j=0}^d\int_{\partial_jL}\int_{\Nu_L(x)}
1_\beta(x,v)\rho_j(x,v)\,d\tH^{d-j}(v)\p d\mu_j(x).
\end{aligned}
\]
Here $\rho_j$ is understood as zero outside $\Phi(E)$. By \eqref{eq-rhoj-nb}, $\rho_j(x,v)>0$ for $\mu_j$-a.e. $x\in \partial_j L$ and  $\tH^{d-j}$-a.e. $v$ in 
\[ \{v\in \Nu_L(x) : (x,v) \in \Phi(E)\},\]
with $j=0,...,d.$  
\vskip 3pt
 
\noindent \emph{Step 2.}
 Returning to $K$,  denote $e_{n+i}=-e_i$ for $i=1,\ldots,n$, and choose $R>0$ such that 
\be \label{eq-KsubCR}
K \subset\Int C_R,\qquad C_R=\{x\in \rn: | \langle x,e_i\rangle|\le R,\ i=1,\ldots,n\}.
\ee 
Denote the $2n$ facets of $C_R$ by $A_1, \ldots,A_{2n}$, with  outer unit normals $e_1,\ldots,e_{2n}$, respectively.
Let $H_i= e_i^\perp + Re_i$, so that $A_i\subset H_i$. 
Now rescale the $A_i$'s  by letting $E_i = Re_i + 2(A_i-Re_i)$.  

For $y\in H_i$, consider the map
\be \label{eq-nork-phii}
\Phi_i(y)=\left(p_K(y),\frac{y-p_K(y)}{d_K(y)}\right) = \left(p_K(y), v_K(y)\right).
\ee 
By Lemma \ref{lem-bilips},  the restriction of  $\Phi_i$  to $E_i$ is bi-Lipschitz.

Applying Step 1 to $K - Re_i$ on $E_i - Re_i \subset e_i^\perp$,  and then translating back, 
we  obtain $2n^2$ finite Borel measures $\mu_{ji}$ and $2n^2$ positive Borel functions $\rho_{ji}(x,v)$ on 
$\Phi_i(E_i) \subset \nor K$   such that, for all Borel $\beta \subset \nor K$ and for $i=1,...,2n$, 
\[ \tH^d( \beta \cap \Phi_i ( E_i) ) = \sum_{j=0}^d
\int_{ \partial_j K }\int_{ \Nu_K(x) }
1_{ \beta \p  \cap \p \Phi_i(E_i) }(x,v) \p \rho_{ji}(x,v)\,d\p \tH^{d-j}(v)\p d \p \mu_{ji}(x).\]
Set  $\rho_{ji}$  to be zero outside $\Phi_i(E_i)$, and set 
$\mu_{ji}( \omega ) = \mu_{ji}( \omega\cap p_K(E_i) )$ 
for every Borel $\omega \subset \partial_j\p K$. 
Note that $\Phi_i(A_i)$'s cover $\nor K$ with only $\tH^d$-null intersections. 
Denote 
\[ \wt M_j(\omega) = \sum_{i=1}^{2n} \mu_{ji}(\omega). \]
There exist Borel functions $h_{ji}$ such that
\[h_{ji} = \frac{d\mu_{ji}}{d\wt M_j}, \qquad {\rm with}~~ 0\le h_{ji} \le 1 ~{\rm and}~  \sum_{i=1}^{2n} h_{ji} =1. \]
Denote 
\[ \wt q_j(x,v) = \sum_{i=1}^{2n}  1_{\Phi_i(A_i)}(x,v)\cdot  \rho_{ji}(x,v) \cdot   h_{ji}(x).  \]
Then we obtain the desired formula \eqref{eq-nb-repznt}. For the positivity of  $\wt q_j$, we obtain it by  the same argument in Step 3 of the proof of Lemma \ref{lem-eq-8.4}, where we notice that for every  $x\in\partial K$, the sets
\[
\{v\in\Nu_K(x):(x,v)\in\Phi_i(\rint \p E_i)\},
\qquad i=1,\ldots,2n,
\]
are relatively open in $\Nu_K(x)$ and cover it.  
 \end{proof}}
 
 \vskip 10pt
 
\noindent {\bf Acknowledgement.} \  No AI tools were used  for the research or composition of this paper.   
Theorem \ref{thmA} was discovered in April 2025. At the end of 2025, when the framework of this paper was done, the author promised  Erwin Lutwak that he would dedicate this paper to him on the occasion of his 80th birthday. However, it took long time  to complete the paper because of complicated geometric-measure-theoretic-details. Since  2026 is coming to an end  and AI  can generate paper easily, the author has to put  this version online.   
The author thanks Changhua Jiao for early discussions on the measure representation, and thanks Daniel Hug for bringing the work of Caravenna and Daneri \cite{CD10} into his attention.

\end{document}